\documentclass[11pt,reqno]{amsart}
\usepackage{amsmath, amssymb, amsthm}
\usepackage{mathtools, array, xcolor}
\usepackage{tikz}
\usetikzlibrary{arrows.meta}
\usepackage[hidelinks]{hyperref}
\usepackage[utf8]{inputenc}

\usepackage[top=1.2in, bottom=.9in, left=.9in, right=.9in]{geometry}
\newtheorem{theorem}{Theorem}[section]
\newtheorem{lemma}[theorem]{Lemma}
\newtheorem{corollary}[theorem]{Corollary}
\newtheorem{proposition}[theorem]{Proposition}

\newtheorem{conjecture}[theorem]{Conjecture}
\newtheorem{question}[theorem]{Question}

\theoremstyle{remark}
\newtheorem*{remark*}{Remark}

\theoremstyle{definition}
\newtheorem{example}{Example}[section]

\numberwithin{equation}{section}
  
\newcommand{\B}{\mathcal{B}}
\newcommand{\Z}{\mathbb{Z}}
\newcommand{\C}{\mathbb{C}}
\newcommand{\vlambda}{\boldsymbol{\lambda}}

\newcommand{\vu}{\mathbf{u}}

\newcommand{\PC}{\mathrm{PC}}
\newcommand{\D}{\mathcal{D}}
\newcommand{\LF}{\mathcal{LF}} 
\newcommand{\CF}{\mathcal{CF}} 
\newcommand{\LT}{\mathcal{LT}} 

\renewcommand{\arraystretch}{1.2}

\tikzset{
  tree edge/.style={line width=0.72pt, line cap=round},
  vertex/.style={circle, fill=black, inner sep=0pt, minimum size=3.8pt},
  root ring/.style={circle, draw=black, line width=0.65pt, inner sep=0pt, minimum size=6.5pt},
  edge label/.style={font=\scriptsize, inner sep=0pt, text=black},
  subtree label/.style={font=\small, text=black},
  color zero/.style={draw=black},
  color one/.style={draw=red},
  color two/.style={draw=blue},
  arr style/.style={-{Stealth[length=2mm]}, line width=0.7pt, draw=black},
  biarr style/.style={
    arrows={Stealth[length=1.5mm]-Stealth[length=1.5mm]},
    line width=0.55pt, draw=black
  }
}

\newcommand{\DrawRoot}[1]{%
  \node[vertex] at (#1) {};
  \node[root ring] at (#1) {};
}

\newcommand{\SForderTree}[4][4]{%
  \begin{tikzpicture}[scale=0.95, baseline=(label.base)]
    \path[use as bounding box] (-1.30,-2.15) rectangle (1.30,0.22);

    \coordinate (r) at (0,0);
    \coordinate (c1) at (-1.10,-0.85);

    \ifnum#1=3
      \coordinate (c2) at (0,-0.85);
      \coordinate (c3) at (1.10,-0.85);
    \else
      \coordinate (c2) at (-0.37,-0.85);
      \coordinate (c3) at ( 0.37,-0.85);
      \coordinate (c4) at ( 1.10,-0.85);
    \fi

    \foreach \j in {1,...,#1}{
      \draw[tree edge, color zero] (r) -- (c\j);
    }

    \foreach \j in {#3}{
      \draw[tree edge, color one] (r) -- (c\j);
      \ifnum#1=3
        \ifnum\j=1 \node[edge label] at (-0.75,-0.32) {$1$}; \fi
        \ifnum\j=2 \node[edge label] at ( 0.16,-0.45) {$1$}; \fi
        \ifnum\j=3 \node[edge label] at ( 0.75,-0.32) {$1$}; \fi
      \else
        \ifnum\j=1 \node[edge label] at (-0.75,-0.32) {$1$}; \fi
        \ifnum\j=2 \node[edge label] at (-0.34,-0.46) {$1$}; \fi
        \ifnum\j=3 \node[edge label] at ( 0.34,-0.46) {$1$}; \fi
        \ifnum\j=4 \node[edge label] at ( 0.75,-0.32) {$1$}; \fi
      \fi
    }

    \foreach \j in {1,...,#1}{
      \node[vertex] at (c\j) {};
    }
    \ifnum#2>0
      \foreach \j in {1,...,#2}{
        \path (c\j) ++(0,-0.75) coordinate (d\j);
        \draw[tree edge, color zero] (c\j) -- (d\j);
        \node[vertex] at (d\j) {};
      }
    \fi

    \DrawRoot{r}
    \node[subtree label] (label) at (0,-1.98) {$#4$};
  \end{tikzpicture}%
}

\makeatletter
\@namedef{subjclassname@2020}{%
  \textup{2020} Mathematics Subject Classification}
\makeatother

\begin{document}

\title[Inequalities and asymptotics for locally colored rooted forests]{Inequalities and asymptotics for locally colored rooted forests and forest-type Fano generalized Bott manifolds}

\author[E. Kim]{Eunmi Kim}
\address{Institute of Convergent Fundamental Studies, Seoul National University of Science and Technology, Seoul 01811, Republic of Korea}
\email{eunmi.kim67@gmail.com; ekim67@seoultech.ac.kr}

\author[S. Park]{Seonjeong Park}
\address{Department of Mathematics Education, Jeonju University, Jeonju 55069, Republic of Korea}
\email{seonjeongpark@jj.ac.kr}

\date{\today}

\begin{abstract} 
Signed rooted forests were used by Higashitani and Kurimoto to study the diffeomorphism classification of Fano Bott manifolds and subsequently by Cho, Lee, Masuda, and Park to classify these manifolds up to toric isomorphism. We prove that the ratios considered by the latter authors are bounded above by \(4\), as they asked, and are eventually increasing. We then extend the forest--tree inequality to locally \(m\)-colored rooted forests, where the colors of edges from each parent to its children may be permuted independently at each parent. We show that, for \(m\geq 2\) and \(n\geq 3\), the number of forest classes on \(n\) vertices is less than twice the number of tree classes. For each fixed \(m\geq 2\), both counting sequences are eventually log-convex. We also establish a bijection between locally \(m\)-colored rooted forests and the toric isomorphism classes of forest-type Fano generalized Bott manifolds with common fiber dimension \((m-1)\).
\end{abstract}

\maketitle

\section{Introduction}\label{sec:intro}

Fano varieties play a central role in algebraic geometry, particularly in birational classification. Batyrev \cite{Batyrev} gave a combinatorial description of smooth toric Fano varieties in terms of primitive collections and primitive relations. Fano Bott manifolds and their generalizations form a family of smooth toric Fano varieties with explicit projective bundle structures (see \cite{Suyama} for a characterization of the Fano condition). Combinatorial descriptions of these manifolds have also been key to studying their geometric and topological properties, particularly in classification and rigidity problems \cite{HK,CLMP1,CLMP2,CLMP3}.

In their study of cohomological rigidity, Higashitani and Kurimoto \cite{HK} associated signed rooted forests with Fano Bott manifolds. This association was further developed by Cho, Lee, Masuda, and Park \cite{CLMP2}, who described the toric isomorphism classes of \(n\)-dimensional Fano Bott manifolds in terms of equivalence classes of signed rooted forests on \(n\) vertices. The equivalence relation is generated by simultaneously reversing the signs of all edges joining a vertex to its children. Under this correspondence, indecomposable Fano Bott manifolds correspond to signed rooted trees.

Let \(f_n^{(2)}\) and \(t_n^{(2)}\) denote the numbers of equivalence classes of signed rooted forests and signed rooted trees on \(n\) vertices, respectively. The computations in~\cite[Table~1]{CLMP2} give
\begin{equation}\label{eq:inequality}
    f_n^{(2)}<2t_n^{(2)}<4f_{n-1}^{(2)}
\end{equation}
for \(3\leq n\leq 10\),
and the authors asked the following question.
\begin{question}\cite[Question~4.5]{CLMP2}\label{question}
    Are the sequences \(\{t_n^{(2)}/t_{n-1}^{(2)}\}_{n\geq 2}\) and \(\{f_n^{(2)}/f_{n-1}^{(2)}\}_{n\geq 2}\) increasing and bounded above by \(4\)?
\end{question}

We prove~\eqref{eq:inequality} for every \(n\geq 3\) and extend its first inequality to locally \(m\)-colored rooted forests. 

Fix \(m\geq2\) and set \(C_m\coloneqq\{0,1,\dots,m-1\}\). An \(m\)-colored rooted forest is a rooted forest in which each edge is assigned a color in \(C_m\). For each vertex \(i\) of an \(m\)-colored rooted forest, we obtain another \(m\)-colored rooted forest by permuting the colors of all the edges connecting \(i\) and its children simultaneously. Considering these operations for all vertices, we obtain an equivalence relation \(\sim\) on the set of isomorphism classes of \(m\)-colored rooted forests. We call the resulting equivalence classes \emph{locally \(m\)-colored rooted forests}. A class whose underlying forest is connected is called a \emph{locally \(m\)-colored rooted tree}. See Section~\ref{sec:orders} for details.

When \(m=2\), we identify the colors $0$ and $1$ with the signs $+$ and $-$, respectively. Under this identification, the equivalence relation agrees with that of \cite{CLMP2}.

For \(m\geq 2\), let \(f_n^{(m)}\) and \(t_n^{(m)}\) denote the numbers of locally \(m\)-colored rooted forests and trees on \(n\) vertices, respectively. We set \(f_0^{(m)}=1\), counting the empty forest. By constructing explicit injections on these colored trees and forests, we obtain the following inequalities.

\begin{theorem}\label{thm:A}
The following inequalities hold:
\begin{enumerate}
    \item $f_n^{(m)}<2t_n^{(m)}$ for $n\geq3$ and \(m\geq 2\); and
    \item $t_n^{(2)}<2f_{n-1}^{(2)}$ for $n\geq1$.
\end{enumerate}
\end{theorem}

For \(m=2\), Theorem~\ref{thm:A} yields~\eqref{eq:inequality} for \(n\geq 3\). It also gives
\[
    t_n^{(2)}<2f_{n-1}^{(2)}<4t_{n-1}^{(2)}
\]
for \(n\geq 4\). Since \(t_2^{(2)}/t_1^{(2)}=1\), \(t_3^{(2)}/t_2^{(2)}=3\), and \(f_2^{(2)}/f_1^{(2)}=2\), both ratio sequences are bounded above by \(4\) for all \(n\geq 2\).

For  \(m = 3\), the inequality \(t_n^{(m)}<2f_{n-1}^{(m)}\) holds only for small \(n\). More precisely,
\[
    t_n^{(3)}<2f_{n-1}^{(3)}\,\,(1\leq n<12),\qquad\text{but}\qquad t_{12}^{(3)}>2f_{11}^{(3)}.
\]
For \(m\geq 3\), numerical computations and our asymptotic analysis suggest that
\[
	2 f^{(m)}_{n-1} < t^{(m)}_n  \quad(n \geq 12) \qquad\text{and}\qquad t^{(m)}_n < 3 f^{(m)}_{n-1} \quad(n \geq 1).
\]

Our asymptotic analysis shows that, for each fixed \(m\geq 2\), both the tree and forest ratios are eventually strictly increasing.

\begin{theorem}\label{thm:B}
For \(m\geq 2\), the sequences \(\{t_n^{(m)}\}\) and \(\{f_n^{(m)}\}\) are log-convex for sufficiently large~\(n\). Consequently, the sequences \(t_n^{(m)}/t_{n-1}^{(m)}\) and \(f_n^{(m)}/f_{n-1}^{(m)}\) are eventually increasing.
\end{theorem}

Combining the upper bound \(4\) obtained from Theorem~\ref{thm:A} with Theorem~\ref{thm:B} for \(m=2\) resolves the boundedness and eventual monotonicity in Question~\ref{question}. 
Furthermore, we associate locally \(m\)-colored rooted forests with a class of Fano generalized Bott manifolds.

\begin{theorem}\label{thm:C}
There is a bijection between locally \(m\)-colored rooted forests on \(n\) vertices and the toric isomorphism classes of forest-type Fano generalized Bott manifolds of height \(n\) and common fiber dimension \((m-1)\).
\end{theorem}

This paper is organized as follows.
In Section~\ref{sec:orders}, we define locally \(m\)-colored rooted forests and choose normalized representatives to give the total orders on the trees and forests. In Section~\ref{sec:injections}, we prove Theorem~\ref{thm:A} by constructing injections and establish a correspondence with rooted connected block graphs. Section~\ref{sec:asymptotics} studies the asymptotic behaviors of \(t_n^{(m)}\) and \(f_n^{(m)}\), from which we deduce Theorem~\ref{thm:B}. Section~\ref{sec:fano} proves the geometric correspondence in Theorem~\ref{thm:C}.

\section{Locally \texorpdfstring{\(m\)}{m}-colored rooted forests and their orders}
\label{sec:orders}
In this section, we introduce locally \(m\)-colored rooted forests, choose normalized representatives, and define the total orders on the tree and forest equivalence classes. These orders will play a crucial role when we construct injective maps in Section~\ref{sec:injections}.

An \emph{$m$-colored rooted forest} is a rooted forest in which each edge is assigned a color in $C_m=\{0,1,\dots,m-1\}$ for $m \ge 2$. Two such forests with vertices $[n]$ are \emph{isomorphic} if there is a permutation of $[n]$ that preserves roots, edges, and edge colors. Let $\mathcal{CF}_n^{(m)}$ denote the set of these isomorphism classes of \(m\)-colored rooted forests with vertices \([n]\). For each vertex \(i\in [n]\) of an \(m\)-colored rooted forest \(F\) on \([n]\) and each permutation \(\pi\) of \(C_m\), the \emph{local color permutation at \(i\) induced by \(\pi\)} (or simply a \emph{recoloring at \(i\)}) applies \(\pi\) simultaneously to the colors of all edges joining \(i\) to its children. Denote the resulting forest by \(r_i^\pi(F)\). Let \(\sim\) be the equivalence relation on \(\CF_n^{(m)}\) generated by the pairs \(([F],[r_i^\pi(F)])\) for all such \(F\), \(i\), and  \(\pi\). We call the resulting equivalence classes \emph{locally \(m\)-colored rooted forests} and denote their set by
\[\LF_n^{(m)}=\CF_n^{(m)}/\sim.\]
A locally $m$-colored rooted forest whose underlying graph is a tree is called a \emph{locally $m$-colored rooted tree}. Let
$\LT_n^{(m)}\subset \LF_n^{(m)}$ denote the set of locally $m$-colored rooted trees.
Set
\[
    \LT^{(m)} = \bigsqcup_{n\geq1}\LT_n^{(m)},
    \qquad
    \LF^{(m)} = \bigsqcup_{n\geq0}\LF_n^{(m)},
\]
where \(\LF_0^{(m)}\) consists of the class of the empty forest.

For a forest $F$, let $|V(F)|$ and $c(F)$ denote the numbers of vertices and connected components, respectively, with \( |V(\varnothing)|=c(\varnothing)=0.\) These quantities are invariant under the equivalence relation~$\sim$.

Let $T\in\CF_n^{(m)}$ with root $v_0$. For each $j\in C_m$, let $\mathcal{T}^j(T)$ be the disjoint union of the subtrees rooted at those children $v$ of $v_0$ for which the edge $(v_0,v)$ has color $j$. Each subtree retains its edge colors from $T$. Then \(T-\{v_0\}\), the graph obtained from \(T\) by deleting the root \(v_0\) and its edges, is the disjoint union of the \(m\)-colored rooted forests $(\mathcal{T}^j(T))_{j\in C_m}$, some of which may be empty.
Any local color permutation at the root \(v_0\) permutes these forests, while local color permutations at other vertices preserve their equivalence classes.
Consequently, the multiset of their equivalence classes depends only on $[T]$.

Conversely, this multiset determines $[T]$. Suppose that $T$ and $T'$ give the same multiset. After applying a suitable recoloring at the root of $T'$, the forests attached to the root by edges of color $j$ in $T$ and $T'$ are equivalent for every $j\in C_m$. The local color permutations realizing these equivalences can be applied independently within the corresponding forests. The resulting color-preserving isomorphisms combine to give an isomorphism of the two trees by matching their roots. Thus $[T]=[T']$. Similarly, a forest equivalence class is determined by the multiset of equivalence classes of its connected components.

We now define a total order $\preceq$ on $\LT^{(m)}$ by choosing a normalized representative of each class. The construction proceeds by induction on the number of vertices.

Suppose that the order and normalized representatives have been defined for all tree classes with fewer than $n$ vertices. For any forest $F$ whose components belong to these classes, let
\[
    L(F)=([U_1],\ldots,[U_\kappa]),
    \qquad
    [U_1]\preceq\cdots\preceq[U_\kappa],
\]
be the sorted list of its component classes, where $\kappa=c(F)$ is the number of connected components of $F$. Such lists are compared lexicographically using $\preceq$; a proper initial sublist is declared smaller. In particular, $L(\varnothing)$ is the empty list.

Let $T$ be an \(m\)-colored rooted tree on $n$ vertices representing a given class $[T]$. First, replace each child subtree by its normalized representative, keeping the colors of the edges joining the root to its children. Then apply a recoloring at the root so that the resulting root forests \(F_j\coloneqq \mathcal{T}^j(T)\), \(j\in C_m\), satisfy the following conditions for  $0\leq j<m-1$:
\[
\begin{aligned}
    &|V(F_j)|\geq |V(F_{j+1})|,\\
    &|V(F_j)|=|V(F_{j+1})|
        \Longrightarrow
        c(F_j)\leq c(F_{j+1}),\\
    &|V(F_j)|=|V(F_{j+1})|\text{ and } c(F_j)=c(F_{j+1})
        \Longrightarrow
        L(F_j)\preceq_{\mathrm{lex}}L(F_{j+1}).
\end{aligned}
\tag{RC}
\]

These rules determine the representative up to color-preserving isomorphism. If the last comparison also gives equality, the two root forests have the same component classes, and their normalized representatives are isomorphic. Hence either choice of colors gives the same rooted tree up to color-preserving isomorphism.

For this representative, consider the multiset
\[
    \mathcal C(T)
    =
    \{(j_1,[U_1]),\ldots,(j_\ell,[U_\ell])\},
\]
where $U_1,\ldots,U_\ell$ are the child subtrees and $j_p$ is the color of the edge joining the root of $T$ to the root of $U_p$, for \(1\leq p\leq \ell\).
When \(j_p<j_q\), we order colored pairs by
\[
    (j_p, [U])<(j_q, [U'])
\]
for all $U,U'$, and compare the second components using $\preceq$ when the colors agree. Sorting $\mathcal C(T)$ gives the normalized child list
\[
    \operatorname{ch}(T)
    =
    \bigl((j_1,[U_1]),\ldots,(j_\ell,[U_\ell])\bigr).
\]

We compare tree classes by the following successive criteria:
\begin{enumerate}
    \item the number of vertices, with fewer vertices first;
    \item the number of children at the root, with fewer children first;
    \item the normalized child list, compared lexicographically.
\end{enumerate}
This extends the order already defined on smaller tree classes.

Every comparison used in constructing a normalized representative on $n$ vertices involves only tree classes with fewer than $n$ vertices. Moreover, the multiset of root-forest classes determines the tree class, and (RC) arranges these classes in a unique order. It follows inductively that
\[
    \operatorname{ch}(T)=\operatorname{ch}(T')
    \quad\Longleftrightarrow\quad
    [T]=[T'].
\]
Thus, the construction defines normalized representatives up to isomorphism and a total order on $\LT^{(m)}$.

For an arbitrary forest class, define $L(F)$ by sorting its component classes using $\preceq$, and set
\[
    [F] \preceq_F [F']
    \quad\Longleftrightarrow\quad
    L(F)\preceq_{\mathrm{lex}}L(F').
\]
Since the multiset of components determines the forest class, this is a total order on $\LF^{(m)}$. The last condition in (RC) can therefore also be written as $ [F_j]\preceq_F [F_{j+1}]$.

The next examples illustrate normalization and the order on \(\LT^{(2)}\) using signed rooted trees.
\begin{example}
Let $A$ and $B$ denote the equivalence classes of the rooted trees with one and two vertices, respectively. Then $A\prec B$.
We abbreviate $(0,A)$ to $+A$, $(1,A)$ to $-A$, and similarly for the signed pairs of $B$.

Consider the following signed rooted trees. The trees $T_1,T_2$ have six vertices, and $T_3,T_4,T_5,T_6$ have seven vertices.
\begin{center}
  \SForderTree{1}{3,4}{T_1}
  \hspace{0.30cm}
  \SForderTree{1}{2,3,4}{T_2}
  \hspace{0.30cm}
  \SForderTree{2}{3,4}{T_3}
  \\[0.30cm]
  \SForderTree{2}{2,4}{T_4}
  \hspace{0.30cm}
  \SForderTree{2}{2,3,4}{T_5}
  \hspace{0.30cm}
  \SForderTree[3]{3}{2,3}{T_6}
\end{center}
Note that \(T_1,T_3,T_4\) are normalized; the normalized representatives of \(T_2,T_5,T_6\) are given as follows:
\begin{center}
  \SForderTree{1}{1}{[T_2]}
  \hspace{0.30cm}
  \SForderTree{2}{1}{[T_5]}
  \hspace{0.30cm}
  \SForderTree[3]{3}{1}{[T_6]}
\end{center}

For each tree, we compute the child list using its normalized representative satisfying (RC). The resulting lists are
\[
\begin{array}{c|cc}
    \hline
    T & |V(T)| & \operatorname{ch}(T)\\
    \hline
    T_1 & 6 & (+A,+B,-A,-A)\\
    T_2 & 6 & (+A,+A,+A,-B)\\
    T_3 & 7 & (+B,+B,-A,-A)\\
    T_4 & 7 & (+A,+B,-A,-B)\\
    T_5 & 7 & (+A,+A,+B,-B)\\
    T_6 & 7 & (+B,+B,-B)\\
    \hline
\end{array}
\]
\smallskip

Since the number of vertices is compared first, both $[T_1]$ and $[T_2]$ precede $[T_3]$, $[T_4]$, $[T_5]$, and $[T_6]$. The roots of $T_1$ and $T_2$ each have four children, so their comparison reduces to the lexicographic comparison of their normalized child lists. The lists of $T_1$ and $T_2$ first differ in their second entries, where $+A\prec +B$, giving
\[
    [T_2]\prec[T_1].
\]

Among the four trees on seven vertices, the root of $T_6$ has three children, whereas the roots of $T_3$, $T_4$, and $T_5$ each have four children. Hence $[T_6]$ precedes $[T_3]$, $[T_4]$, and $[T_5]$.

The lists of $T_4$ and $T_5$ first differ in their second entries, whereas those of $T_3$ and $T_4$ first differ in their first entries. In both comparisons, $+A\prec +B$. Thus,
\[
    [T_5]\prec[T_4]\prec[T_3].
\]
Combining these comparisons, we obtain
\[
    [T_2]\prec[T_1]\prec[T_6]\prec[T_5]\prec[T_4]\prec[T_3].
\]
\end{example}

\begin{example}
Let $A$ and $B$ be the rooted trees on one and two vertices, respectively. Let $P$ be the three-vertex path rooted at an endpoint, and let $S$ be the three-vertex star rooted at its center. Color every edge of these trees by $0$. The four trees are normalized. We have $[A]\prec[B]$ by the number of vertices and $[P]\prec[S]$ by the number of children at the root.

Construct a $3$-colored rooted tree $T$ by attaching $S$ to a new root by an edge of color $0$, the components of $A\sqcup B$ by edges of
color $1$, and $P$ by an edge of color $2$. The root forests and their orders before and after normalization are
\begin{center}
\begin{tabular}{c|ccc}
    \hline
    Color & $0$ & $1$ & $2$\\
    \hline
    Before normalization & $S$ & $A\sqcup B$ & $P$\\
    After normalization  & $P$ & $S$ & $A\sqcup B$\\
    \hline
\end{tabular}
\end{center}
\smallskip
All three root forests have three vertices. The forests $P$ and $S$ come before $A\sqcup B$ because each has one component. Between $P$ and $S$, the component lists are $([P])$ and $([S])$, so $P$ comes first. Thus the recoloring at the root given by $0\mapsto1$, $1\mapsto2$, and $2\mapsto0$ yields a normalized representative $T_{\mathrm{norm}}$.

\begin{center}
\begin{tikzpicture}
  \begin{scope}
    \coordinate (r)  at ( 0.00, 0.00);
    \coordinate (p)  at (-1.80,-0.85);
    \coordinate (s)  at (-0.60,-0.85);
    \coordinate (a)  at ( 0.60,-0.85);
    \coordinate (b)  at ( 1.80,-0.85);
    \coordinate (p1) at (-1.80,-1.65);
    \coordinate (p2) at (-1.80,-2.45);
    \coordinate (s1) at (-0.98,-1.65);
    \coordinate (s2) at (-0.22,-1.65);
    \coordinate (b1) at ( 1.80,-1.65);

    \draw[tree edge,color two]  (r) -- node[edge label,pos=.52,above=1.5pt] {$2$} (p);
    \draw[tree edge,color zero] (r) -- node[edge label,pos=.55,left=2.5pt]  {$0$} (s);
    \draw[tree edge,color one]  (r) -- node[edge label,pos=.55,right=2.5pt] {$1$} (a);
    \draw[tree edge,color one]  (r) -- node[edge label,pos=.52,above=1.5pt] {$1$} (b);

    \draw[tree edge,color zero] (p)  -- node[edge label,midway,left=2.5pt]  {$0$} (p1);
    \draw[tree edge,color zero] (p1) -- node[edge label,midway,left=2.5pt]  {$0$} (p2);
    \draw[tree edge,color zero] (s)  -- node[edge label,midway,left=2.5pt]  {$0$} (s1);
    \draw[tree edge,color zero] (s)  -- node[edge label,midway,right=2.5pt] {$0$} (s2);
    \draw[tree edge,color zero] (b)  -- node[edge label,midway,left=2.5pt]  {$0$} (b1);

    \foreach \v in {p,s,a,b,p1,p2,s1,s2,b1}
      \node[vertex] at (\v) {};
    \DrawRoot{r}
    \node[subtree label] at (0,.48) {$T$};
    \node[subtree label] at (-1.80,-2.85) {$P$};
    \node[subtree label] at (-0.60,-2.85) {$S$};
    \node[subtree label] at ( 0.60,-2.85) {$A$};
    \node[subtree label] at ( 1.80,-2.85) {$B$};
  \end{scope}

  \begin{scope}[xshift=4.75cm]
    \coordinate (r)  at ( 0.00, 0.00);
    \coordinate (p)  at (-1.80,-0.85);
    \coordinate (s)  at (-0.60,-0.85);
    \coordinate (a)  at ( 0.60,-0.85);
    \coordinate (b)  at ( 1.80,-0.85);
    \coordinate (p1) at (-1.80,-1.65);
    \coordinate (p2) at (-1.80,-2.45);
    \coordinate (s1) at (-0.98,-1.65);
    \coordinate (s2) at (-0.22,-1.65);
    \coordinate (b1) at ( 1.80,-1.65);

    \draw[tree edge,color zero]  (r) -- node[edge label,pos=.52,above=1.5pt] {$0$} (p);
    \draw[tree edge,color one] (r) -- node[edge label,pos=.55,left=2.5pt]  {$1$} (s);
    \draw[tree edge,color two]  (r) -- node[edge label,pos=.55,right=2.5pt] {$2$} (a);
    \draw[tree edge,color two]  (r) -- node[edge label,pos=.52,above=1.5pt] {$2$} (b);

    \draw[tree edge,color zero] (p)  -- node[edge label,midway,left=2.5pt]  {$0$} (p1);
    \draw[tree edge,color zero] (p1) -- node[edge label,midway,left=2.5pt]  {$0$} (p2);
    \draw[tree edge,color zero] (s)  -- node[edge label,midway,left=2.5pt]  {$0$} (s1);
    \draw[tree edge,color zero] (s)  -- node[edge label,midway,right=2.5pt] {$0$} (s2);
    \draw[tree edge,color zero] (b)  -- node[edge label,midway,left=2.5pt]  {$0$} (b1);

    \foreach \v in {p,s,a,b,p1,p2,s1,s2,b1}
      \node[vertex] at (\v) {};
    \DrawRoot{r}
    \node[subtree label] at (0,.48) {$T_{\mathrm{norm}}$};
    \node[subtree label] at (-1.80,-2.85) {$P$};
    \node[subtree label] at (-0.60,-2.85) {$S$};
    \node[subtree label] at ( 0.60,-2.85) {$A$};
    \node[subtree label] at ( 1.80,-2.85) {$B$};
  \end{scope}

  \begin{scope}[xshift=9.50cm]
    \coordinate (r)  at ( 0.00, 0.00);
    \coordinate (p)  at (-1.80,-0.85);
    \coordinate (q)  at (-0.60,-0.85);
    \coordinate (a)  at ( 0.60,-0.85);
    \coordinate (b)  at ( 1.80,-0.85);
    \coordinate (p1) at (-1.80,-1.65);
    \coordinate (p2) at (-1.80,-2.45);
    \coordinate (q1) at (-0.60,-1.65);
    \coordinate (q2) at (-0.60,-2.45);
    \coordinate (b1) at ( 1.80,-1.65);

    \draw[tree edge,color zero] (r) -- node[edge label,pos=.52,above=1.5pt] {$0$} (p);
    \draw[tree edge,color one]  (r) -- node[edge label,pos=.55,left=2.5pt]  {$1$} (q);
    \draw[tree edge,color two]  (r) -- node[edge label,pos=.55,right=2.5pt] {$2$} (a);
    \draw[tree edge,color two]  (r) -- node[edge label,pos=.52,above=1.5pt] {$2$} (b);

    \draw[tree edge,color zero] (p)  -- node[edge label,midway,left=2.5pt] {$0$} (p1);
    \draw[tree edge,color zero] (p1) -- node[edge label,midway,left=2.5pt] {$0$} (p2);
    \draw[tree edge,color zero] (q)  -- node[edge label,midway,left=2.5pt] {$0$} (q1);
    \draw[tree edge,color zero] (q1) -- node[edge label,midway,left=2.5pt] {$0$} (q2);
    \draw[tree edge,color zero] (b)  -- node[edge label,midway,left=2.5pt] {$0$} (b1);

    \foreach \v in {p,q,a,b,p1,p2,q1,q2,b1}
      \node[vertex] at (\v) {};
    \DrawRoot{r}
    \node[subtree label] at (0,.48) {$T'$};
    \node[subtree label] at (-1.80,-2.85) {$P$};
    \node[subtree label] at (-0.60,-2.85) {$P$};
    \node[subtree label] at ( 0.60,-2.85) {$A$};
    \node[subtree label] at ( 1.80,-2.85) {$B$};
  \end{scope}
\end{tikzpicture}
\end{center}

Now form $T'$ by replacing the copy of $S$ in $T_{\mathrm{norm}}$ with a second copy of $P$, using the same attachment color. The resulting tree is also normalized. Both trees have ten vertices and four children at the root. Their normalized child lists are
\[
\begin{aligned}
    \operatorname{ch}(T_{\mathrm{norm}}) &= \big((0,[P]),(1,[S]),(2,[A]),(2,[B])\big),\\
    \operatorname{ch}(T') &= \big((0,[P]),(1,[P]),(2,[A]),(2,[B])\big).
\end{aligned}
\]
The lists first differ in the second entry. Since $[P]\prec[S]$, we obtain $[T']\prec[T]$.
\end{example}

From now on, we use normalized representatives for tree classes and their disjoint unions for forest classes. We omit brackets when no confusion can arise. For a normalized tree $T$, write \(\mathcal{T}^j(T)=F_j\) for \(j\in C_m\). In particular, these forests satisfy (RC). Also, whenever
\[
    F=\{T_1,\ldots,T_k\},
    \qquad
    [T_1]\preceq\cdots\preceq[T_k],
\]
we have
\[
    |V(T_1)|\leq\cdots\leq|V(T_k)|.
\]

\section{Injections and counting inequalities}
\label{sec:injections}
In this section, we prove the inequalities on the numbers \(f_n^{(m)}\) and \(t_n^{(m)}\) in Theorem~\ref{thm:A} by constructing suitable injections. We also describe a correspondence between locally \(m\)-colored rooted trees and rooted connected block graphs.

For $n\geq1$ and \(m\geq 2\), set
\[
    f_n^{(m)}=|\LF_n^{(m)}|,
    \qquad
    t_n^{(m)}=|\LT_n^{(m)}|,
\]
and
\[
    \D_n^{(m)}
    =
    \LF_n^{(m)}\setminus \LT_n^{(m)},
    \qquad
    d_n^{(m)}=|\D_n^{(m)}|.
\]
We also set $f_0^{(m)}=1$. For $n\geq0$, let $\mathcal E_n$ denote the forest of $n$ isolated vertices, with $\mathcal E_0=\varnothing$.

\begin{theorem}\label{thm:phi}
Let $m \ge 2$ be an integer. For $n\geq2$, there is an injection
\[
    \phi_m\colon\D_n^{(m)}\longrightarrow\LT_n^{(m)}.
\]
Moreover, $\phi_m$ is not surjective for $n\geq3$.
\end{theorem}

\begin{proof}
Let $F\in\D_n^{(m)}$, and write its normalized tree components as
\[
    F=\{T_1,\ldots,T_k\},
    \qquad
    [T_1]\preceq\cdots\preceq[T_k].
\]
Since $F$ is disconnected, $k\geq2$.
By the definition of $\preceq$,
\[
    |V(T_1)|\leq\cdots\leq|V(T_k)|.
\]

Let $\rho_1$ be the root of $T_1$, and let  \(\mathcal{P}_j=\mathcal{T}^j(T_1)\) denote the root forest of \(T_1\) corresponding to the color \(j\in C_m\). Put \(p_j=|V(\mathcal{P}_j)|\) for \(j=0,1,\dots,m-1\).
Convention~(RC) gives $p_0\geq p_1\geq \dots\geq p_{m-1}$.

Let \(\pi_0\) be the permutation of \(C_m\) swapping \(0\) and \(1\) and fixing all other elements. Construct an \(m\)-colored rooted tree $T_F$ by applying $r_{\rho_1}^{\pi_0}$ to $T_1$ and then joining the root of each~$T_j$, for $j=2,\ldots,k$, to $\rho_1$ by a \(0\)-color edge. Then, the root forests of \(T_F\) are given as follows: 
\begin{align*}
    &\mathcal T^0(T_F)
    =
    \mathcal{P}_1 \sqcup\{T_2,\ldots,T_k\},\\
    &\mathcal{T}^1(T_F)=\mathcal P_0,\\
    &\mathcal{T}^j(T_F)=\mathcal{P}_j\quad (j=2,\dots,m-1).
\end{align*}
The construction preserves the total number of vertices, so
$T_F$ has $n$ vertices.

For $j\geq2$, we have
\[
    |V(T_j)|
    \geq |V(T_1)|
    =1+p_0+p_1+\dots+p_{m-1}.
\]
Consequently,
\[
\begin{aligned}
    |V(\mathcal T^{0}(T_F))|
    =p_1+\sum_{j=2}^{k}|V(T_j)|
    &\geq p_1+|V(T_2)|\\
    &\geq 1+p_0+2p_1
    >p_0.
\end{aligned}
\]
Thus, the color-\(0\) root forest has strictly more vertices than any other root forest. The other root forests appear in the same order as in \(T_1\) and hence satisfy (RC). All its child subtrees are already normalized, so $T_F$ itself is a normalized representative.

Now we define \(\phi_m(F)=[T_F]\). The least component class of $F$, its normalized representative, and the multiset of remaining component classes are determined by $F$. If the least class occurs more than once, choosing a different copy gives an isomorphic result. Hence $\phi_m$ is well-defined.

We recover $F$ from $\phi_m(F)$ as follows. In the normalized representative $T_F$, the $1$-colored root forest is $\mathcal P_0$, so $p_0$ is recovered as its number of vertices. Every component $U$ of $\mathcal P_1$ satisfies
\[
    |V(U)|\leq p_1\leq p_0,
\]
whereas
\[
    |V(T_j)|\geq1+p_0+p_1>p_0
    \qquad(j\geq2).
\]
Therefore, the components of the \(0\)-colored root forest having more than $p_0$ vertices are precisely $T_2,\ldots,T_k$. The remaining components form $\mathcal P_1$.

For \(j\geq 2\), we have \(\mathcal{P}_j=\mathcal{T}^j(T_F)\). Recover $T_1$ by adjoining a root and attaching each component of $\mathcal P_j$ by an edge of color~\(j\), for every \(j\in C_m\). This recovers \(F\), so $\phi_m$ is injective.

For non-surjectivity, observe that every normalized tree in the image satisfies
\[
    |V(\mathcal T^0(T))|
    >
    |V(\mathcal T^j(T))|, (j>0)
\]
and \(\mathcal T^0(T)\) contains a component with more vertices than the other root forests \(\mathcal T^j(T)\) for every \(j>0\).

For $n\geq3$, let $St_n$ be the rooted star with $(n-2)$ \(0\)-color leaf edges and one \(1\)-color leaf edge. This representative satisfies (RC). For $n=3$, its two root forests have the same number of vertices, so it fails the first property above. For $n\geq4$, \(\mathcal T^1(St_n)\) has one vertex, and every component of \(\mathcal T^0(St_n)\) also has one vertex, so it fails the second property. Hence
\[
    [St_n]\notin\operatorname{im}(\phi_m)
    \qquad(n\geq3). \qedhere
\]
\end{proof}

From the map $\phi_m$, we give the proof of the first inequality in Theorem~\ref{thm:A}.
\begin{proof}[Proof of Theorem~\ref{thm:A} (1)]
The map $\phi_m$ in Theorem~\ref{thm:phi} gives the strict inequality $d_n^{(m)} < t_n^{(m)}$ for $n \ge 3$. Since $f_n^{(m)} = t_n^{(m)} + d_n^{(m)}$, it follows that $f_n^{(m)} < 2t_n^{(m)}$ for all $n \geq 3$ and $m \geq 2$.
\end{proof}

\begin{example}\label{ex:phi-isolated}
Let $F=\mathcal E_4$ be the forest consisting of four isolated vertices. The selected component $T_1$ is a single vertex, so $\mathcal T^j(T_1)=\varnothing$ for every \(j\). The construction retains this vertex as the root and joins each of the other three vertices to it by a \(0\)-color edge.
Thus, $\phi_2(\mathcal E_4)$ is the rooted star on four vertices with all edges positive.
\smallskip
\begin{center}
\begin{tikzpicture}
  \foreach \j in {0,1,2,3}{
    \coordinate (v\j) at (0.75*\j, 0);
    \DrawRoot{v\j}
  }
  \node[subtree label] at (1.125, -0.85) {$\mathcal{E}_4$};

  \draw[arr style] (3.15, 0) -- node[above=3pt, edge label] {$\phi_2$} (4.55, 0);

  \begin{scope}[xshift=6.45cm, yshift=0.52cm]
    \coordinate (r) at (0,0);
    \coordinate (c1) at (-0.95,-0.90);
    \coordinate (c2) at ( 0.00,-0.90);
    \coordinate (c3) at ( 0.95,-0.90);

    \draw[tree edge, color zero] (r) -- node[edge label, pos=.55, above=2pt] {$0$} (c1);
    \draw[tree edge, color zero] (r) -- node[edge label, pos=.65, left=2pt]  {$0$} (c2);
    \draw[tree edge, color zero] (r) -- node[edge label, pos=.55, above=2pt] {$0$} (c3);

    \foreach \v in {c1,c2,c3} \node[vertex] at (\v) {};
    \DrawRoot{r}
    \node[subtree label] at (0, -1.37) {$\phi_2(\mathcal{E}_4)$};
  \end{scope}
\end{tikzpicture}
\end{center}
In particular,
\[
  \mathcal T^{0}(\phi_2(\mathcal E_4))=\mathcal E_3,
  \qquad
  \mathcal T^{1}(\phi_2(\mathcal E_4))=\varnothing.
\]
\end{example}

\begin{example}\label{ex:phi-nonempty}
Let $F=\{T_1,T_2,T_3\}$ with $m=3$. Construct $T_1$ by attaching a two-vertex rooted path $\mathcal{P}_0$ to a new root by a \(0\)-color edge and single vertices $\mathcal{P}_1$ and $\mathcal{P}_2$ by a \(1\)-color edge and a \(2\)-color edge, respectively. 
The edge within $\mathcal{P}_0$ is \(0\)-colored. Let $T_2$ and $T_3$ be stars on five vertices rooted at their centers: 
all edges of $T_2$ are \(0\)-colored, whereas $T_3$ has two \(0\)-color edges, one \(1\)-colored edge, and one \(2\)-colored edge.
These representatives satisfy (RC), and
\[
  |V(T_1)|=|V(T_2)|=|V(T_3)|=5,
  \qquad [T_1]\prec[T_2]\prec[T_3].
\]
To obtain $\phi_3(F)$, swap \(0\)-color and \(1\)-color at the root of $T_1$
and attach $T_2$ and $T_3$ there by \(0\)-color edges. Hence, we have
\[
  \mathcal T^0(\phi_3(F))=\mathcal P_1\sqcup\{T_2,T_3\},
  \qquad
  \mathcal T^1(\phi_3(F))=\mathcal P_0, \quad\text{and}\quad 
  \mathcal T^2(\phi_3(F))=\mathcal P_2.
\]
\smallskip
\begin{center}
\begin{tikzpicture}[scale=0.95]
  \begin{scope}[xshift=0cm, yshift=0cm]
    \coordinate (r1) at (0,0);
    \coordinate (p0) at (-1.00,-1.05);
    \coordinate (p0b) at (-1.00,-1.95);
    \coordinate (p1) at (0.00,-1.05);
    \coordinate (p2) at (1.00,-1.05);

    \draw[tree edge, color zero] (r1) -- node[edge label, pos=.55, above=2pt] {$0$} (p0);
    \draw[tree edge, color zero] (p0) -- node[edge label, midway, left=3pt]  {$0$} (p0b);
    \draw[tree edge, color one]  (r1) -- node[edge label, pos=.65, right=2pt] {$1$} (p1);
    \draw[tree edge, color two]  (r1) -- node[edge label, pos=.55, above=2pt] {$2$} (p2);

    \foreach \v in {p0,p0b,p1,p2} \node[vertex] at (\v) {};
    \DrawRoot{r1}
    \node[subtree label] at (-1.00,-2.35) {$\mathcal{P}_0$};
    \node[subtree label] at ( 0.00,-1.45) {$\mathcal{P}_1$};
    \node[subtree label] at ( 1.00,-1.45) {$\mathcal{P}_2$};
    \node[subtree label] at ( 0.00,-2.95) {$T_1$};
  \end{scope}

  \begin{scope}[xshift=2.85cm, yshift=0cm]
    \coordinate (r2) at (0,0);
    \coordinate (u1) at (-1.05,-1.05);
    \coordinate (u2) at (-0.35,-1.05);
    \coordinate (u3) at ( 0.35,-1.05);
    \coordinate (u4) at ( 1.05,-1.05);

    \draw[tree edge, color zero] (r2) -- node[edge label, pos=.55, above=2pt] {$0$} (u1);
    \draw[tree edge, color zero] (r2) -- node[edge label, pos=.70, left=2pt]  {$0$} (u2);
    \draw[tree edge, color zero] (r2) -- node[edge label, pos=.70, right=2pt] {$0$} (u3);
    \draw[tree edge, color zero] (r2) -- node[edge label, pos=.55, above=2pt] {$0$} (u4);

    \foreach \v in {u1,u2,u3,u4} \node[vertex] at (\v) {};
    \DrawRoot{r2}
    \node[subtree label] at (0,-2.95) {$T_2$};
  \end{scope}

  \begin{scope}[xshift=5.75cm, yshift=0cm]
    \coordinate (r3) at (0,0);
    \coordinate (w1) at (-1.05,-1.05);
    \coordinate (w2) at (-0.35,-1.05);
    \coordinate (w3) at ( 0.35,-1.05);
    \coordinate (w4) at ( 1.05,-1.05);

    \draw[tree edge, color zero] (r3) -- node[edge label, pos=.55, above=2pt] {$0$} (w1);
    \draw[tree edge, color zero] (r3) -- node[edge label, pos=.70, left=2pt]  {$0$} (w2);
    \draw[tree edge, color one]  (r3) -- node[edge label, pos=.70, right=2pt] {$1$} (w3);
    \draw[tree edge, color two]  (r3) -- node[edge label, pos=.55, above=2pt] {$2$} (w4);

    \foreach \v in {w1,w2,w3,w4} \node[vertex] at (\v) {};
    \DrawRoot{r3}
    \node[subtree label] at (0,-2.95) {$T_3$};
  \end{scope}

  \node[subtree label] at (2.85,-3.60) {$F=\{T_1,T_2,T_3\}$};

  \draw[arr style] (7.35,-1.25) -- node[above=3pt, edge label] {$\phi_3$} (8.45,-1.25);

  \begin{scope}[xshift=11.75cm, yshift=0cm]
    \coordinate (r)   at (0,0);
    \coordinate (p1o) at (-2.75,-1.05);
    \coordinate (r2o) at (-1.55,-1.05);
    \coordinate (r3o) at ( 0.45,-1.05);
    \coordinate (p0o) at ( 1.90,-1.05);
    \coordinate (p0ob) at (1.90,-1.95);
    \coordinate (p2o) at ( 2.85,-1.05);

    \draw[tree edge, color zero] (r) -- node[edge label, pos=.55, above=2pt] {$0$} (p1o);
    \draw[tree edge, color zero] (r) -- node[edge label, pos=.62, left=2pt]  {$0$} (r2o);
    \draw[tree edge, color zero] (r) -- node[edge label, pos=.68, right=2pt] {$0$} (r3o);
    \draw[tree edge, color one]  (r) -- node[edge label, pos=.62, right=2pt] {$1$} (p0o);
    \draw[tree edge, color two]  (r) -- node[edge label, pos=.55, above=2pt] {$2$} (p2o);
    \draw[tree edge, color zero] (p0o) -- node[edge label, midway, left=3pt] {$0$} (p0ob);

    \foreach \dx/\j in {-0.66/1, -0.22/2, 0.22/3, 0.66/4}{
      \coordinate (u2\j) at (-1.55+\dx, -1.95);
      \node[vertex] at (u2\j) {};
      \draw[tree edge, color zero] (r2o) -- (u2\j);
    }

    \coordinate (w31) at (-0.21,-1.95);
    \coordinate (w32) at ( 0.23,-1.95);
    \coordinate (w33) at ( 0.67,-1.95);
    \coordinate (w34) at ( 1.11,-1.95);
    \draw[tree edge, color zero] (r3o) -- (w31);
    \draw[tree edge, color zero] (r3o) -- (w32);
    \draw[tree edge, color one]  (r3o) -- (w33);
    \draw[tree edge, color two]  (r3o) -- (w34);

    \foreach \v in {p1o,r2o,r3o,p0o,p0ob,p2o,w31,w32,w33,w34}
      \node[vertex] at (\v) {};
    \DrawRoot{r}
    \node[subtree label] at (-2.75,-1.45) {$\mathcal{P}_1$};
    \node[subtree label] at (-1.55,-2.35) {$T_2$};
    \node[subtree label] at ( 0.45,-2.35) {$T_3$};
    \node[subtree label] at ( 1.90,-2.35) {$\mathcal{P}_0$};
    \node[subtree label] at ( 2.85,-1.45) {$\mathcal{P}_2$};
    \node[subtree label] at ( 0.00,-3.60) {$\phi_3(F)$};
  \end{scope}
\end{tikzpicture}
\end{center}
To recover $F$, note that the components of \(\mathcal T^0(\phi_3(F))\)
have sizes $1, 5$, and $5$. The two components larger than $|V(\mathcal{P}_0)|=2$ are
precisely $T_2$ and $T_3$, and the remaining component is $\mathcal{P}_1$.
\end{example}

\begin{theorem}\label{thm:psi}
For $n\geq1$, there is an injection
\[
    \psi\colon
    \LT_n^{(2)}
    \longrightarrow
    \{0,1\}\times \LF^{(2)}_{n-1}.
\]
Moreover, $\psi$ is not surjective.
\end{theorem}

\begin{proof}
For the one-vertex tree, define \(\psi(T)=(0,\varnothing).\) Now suppose that $n\geq2$, and let $T$ be the normalized representative of a class in $\LT_n^{(2)}$. Write
\[
    \mathcal P=\mathcal T^{0}(T),
    \qquad
    \mathcal Q=\mathcal T^{1}(T),
    \qquad
    p=|V(\mathcal P)|,
    \qquad
    q=|V(\mathcal Q)|.
\]
Then
\[
    p\geq q,
    \qquad
    p+q=n-1,
\]
and $\mathcal P$ is nonempty.

Define
\[
    \psi(T)=
    \begin{cases}
        \bigl(0,\mathcal P\sqcup\mathcal Q\bigr),
            & \text{if } c(\mathcal P)=1,\\[2mm]
        \bigl(1,\{\phi_2(\mathcal P)\}\sqcup\mathcal Q\bigr),
            & \text{if } c(\mathcal P)\geq2.
    \end{cases}
\]
In the second case, $p\geq2$ and $\mathcal P\in\D_p^{(2)}$, so Theorem~\ref{thm:phi} applies. Since $\phi_2$ preserves the number of vertices, the second coordinate of $\psi(T)$ has $n-1$ vertices in both cases. The normalized representative is unique up to isomorphism, and $\phi_2$ is well-defined on forest classes. Thus the displayed rule depends only on $[T]$ and defines the required map $\psi$.

To prove injectivity, we recover $[T]$ from $\psi(T)$. The case $n=1$ is immediate, so retain the assumption $n\geq2$.

Suppose first that the first coordinate of \(\psi(T)\) is $0$, and write $\mathcal P=\{A\}$. Then
\[
    |V(A)|=p\geq q=|V(\mathcal Q)|.
\]
Hence $A$ is the unique largest component of
$\mathcal P\sqcup\mathcal Q$, unless
\[
    \mathcal Q=\{B\},
    \qquad
    |V(B)|=|V(A)|=p.
\]
In this exceptional case, both root forests have the same number of vertices and one component. The last condition in (RC) therefore gives \( [A]\preceq[B].\) Thus, $A$ is recovered as the smaller of the two component classes; if the classes coincide, either choice suffices. This recovers $\mathcal P$ and $\mathcal Q$.

Suppose next that the first coordinate is $1$, and put \(A=\phi_2(\mathcal P).\) Then $|V(A)|=p$. If $p>q$, every component of $\mathcal Q$ has fewer than $p$ vertices. If $p=q$, convention~(RC) gives
\[
    c(\mathcal Q)\geq c(\mathcal P)\geq2,
\]
so every component $U$ of $\mathcal Q$ satisfies
\[
    |V(U)|\leq q-(c(\mathcal Q)-1)\leq p-1.
\]
Therefore, $A$ is the unique largest component of the second coordinate.

By the injectivity of $\phi_2$, the forest $\mathcal P$ is uniquely recovered from $A$. The remaining components form $\mathcal Q$. In either case, adjoining a root and attaching $\mathcal P$ by \(0\)-colored edges and $\mathcal Q$ by \(1\)-colored edges recovers
the class of $T$. Thus, $\psi$ is injective.

Whenever the first coordinate of $\psi(T)$ is $1$, its second coordinate contains the connected component $\phi_2(\mathcal P)$, which has at least two vertices. Consequently, 
\[
    (1,\mathcal E_{n-1})
    \notin\operatorname{im}(\psi)
    \qquad(n\geq1),
\]
which implies that $\psi$ is not surjective.
\end{proof}

The map $\psi$ proves the second inequality in  Theorem~\ref{thm:A}.
\begin{proof}[Proof of Theorem~\ref{thm:A} (2)]
From the map $\psi$ in Theorem~\ref{thm:psi}, we have
\[
    t_n^{(2)}
    <
    \bigl|\{0,1\}\times\LF_{n-1}^{(2)}\bigr|
    =
    2f_{n-1}^{(2)}
    \qquad(n\geq1). \qedhere
\]
\end{proof}

\begin{example}\label{ex:psi-zero}
Let $A$ be the path on three vertices rooted at an endpoint, and let $B$ be the star on three vertices rooted at its center, with all edges \(0\)-colored
in both trees.  The roots of $A$ and $B$ have one and two children, respectively, so $[A]\prec[B]$. Construct $T$ by attaching $A$ to a new root by a \(0\)-colored edge and $B$ by a \(1\)-colored edge. Then
\[
  \mathcal P=\{A\},\qquad \mathcal Q=\{B\},\qquad
  p=q=3,\qquad c(\mathcal P)=c(\mathcal Q)=1.
\]
Moreover, $\mathcal P\prec_F\mathcal Q$, so $T$ satisfies (RC). Since $c(\mathcal P)=1$, we have $\psi(T)=(0,\{A,B\})$.
\smallskip
\begin{center}
\begin{tikzpicture}
  \coordinate (r)  at ( 0.00, 0.00);
  \coordinate (a1) at (-0.95,-0.80);
  \coordinate (a2) at (-0.95,-1.55);
  \coordinate (a3) at (-0.95,-2.30);
  \coordinate (b1) at ( 0.95,-0.80);
  \coordinate (b2) at ( 0.40,-1.55);
  \coordinate (b3) at ( 1.50,-1.55);

  \draw[tree edge, color zero] (r)  -- node[edge label, pos=.52, left=2pt]  {$0$} (a1);
  \draw[tree edge, color zero] (a1) -- node[edge label, midway, left=3pt]  {$0$} (a2);
  \draw[tree edge, color zero] (a2) -- node[edge label, midway, left=3pt]  {$0$} (a3);
  \draw[tree edge, color one]  (r)  -- node[edge label, pos=.52, right=2pt] {$1$} (b1);
  \draw[tree edge, color zero] (b1) -- node[edge label, pos=.52, left=2pt]  {$0$} (b2);
  \draw[tree edge, color zero] (b1) -- node[edge label, pos=.52, right=2pt] {$0$} (b3);

  \foreach \v in {a1,a2,a3,b1,b2,b3} \node[vertex] at (\v) {};
  \DrawRoot{r}
  \node[subtree label] at (-0.95,-2.72) {$\mathcal{P}=\{A\}$};
  \node[subtree label] at ( 0.95,-2.72) {$\mathcal{Q}=\{B\}$};
  \node[subtree label] at ( 0.00,-3.22) {$T$};

  \draw[arr style] (2.15,-1.15) -- node[above=5pt, edge label] {$\psi$} (3.45,-1.15);

  \begin{scope}[xshift=4.60cm]
    \coordinate (oa1) at (0.00,-0.80);
    \coordinate (oa2) at (0.00,-1.55);
    \coordinate (oa3) at (0.00,-2.30);
    \coordinate (ob1) at (2.10,-0.80);
    \coordinate (ob2) at (1.55,-1.55);
    \coordinate (ob3) at (2.65,-1.55);

    \draw[tree edge, color zero] (oa1) -- node[edge label, midway, left=3pt]  {$0$} (oa2);
    \draw[tree edge, color zero] (oa2) -- node[edge label, midway, left=3pt]  {$0$} (oa3);
    \draw[tree edge, color zero] (ob1) -- node[edge label, pos=.52, left=2pt]  {$0$} (ob2);
    \draw[tree edge, color zero] (ob1) -- node[edge label, pos=.52, right=2pt] {$0$} (ob3);

    \foreach \v in {oa2,oa3,ob2,ob3} \node[vertex] at (\v) {};
    \DrawRoot{oa1}
    \DrawRoot{ob1}
    \node[subtree label] at (0.00,-2.72) {$A$};
    \node[subtree label] at (2.10,-2.72) {$B$};
    \node[subtree label] at (1.05,-3.22) {$(0,\{A,B\})$};
  \end{scope}
\end{tikzpicture}
\end{center}
Although the output components have equal size, $A$ is recovered as the $\preceq$-smaller component. Thus (RC) determines which component was
attached to the deleted root by a \(0\)-colored edge.
\end{example}

\begin{example}\label{ex:psi-one}
Let $B$ be the rooted path on two vertices with a \(0\)-color edge. Construct $T$ by attaching four copies of $B$ to a new root, two by \(0\)-color
edges and two by \(1\)-color edges. Thus
\[
  \mathcal P=\mathcal Q=\{B,B\},\qquad
  p=q=4,\qquad c(\mathcal P)=c(\mathcal Q)=2.
\]
The two root forests represent the same class, so $T$ satisfies (RC). To form $\phi_2(\mathcal P)$, take one copy of $B$, change the color of the edge incident to its root from $0$ to $1$, and attach the other copy of $B$ to that root by a $0$-color edge. Consequently,
\[
  \psi(T)=(1,\{\phi_2(\mathcal P)\}\sqcup\mathcal Q)
                 =(1,\{\phi_2(\mathcal P),B,B\}).
\]
\smallskip
\begin{center}
\begin{tikzpicture}
  \coordinate (r)  at ( 0.00, 0.00);
  \coordinate (c1) at (-1.75,-0.90);
  \coordinate (d1) at (-1.75,-1.70);
  \coordinate (c2) at (-0.60,-0.90);
  \coordinate (d2) at (-0.60,-1.70);
  \coordinate (c3) at ( 0.60,-0.90);
  \coordinate (d3) at ( 0.60,-1.70);
  \coordinate (c4) at ( 1.75,-0.90);
  \coordinate (d4) at ( 1.75,-1.70);

  \draw[tree edge, color zero] (r)  -- node[edge label, pos=.50, left=2pt]  {$0$} (c1);
  \draw[tree edge, color zero] (c1) -- node[edge label, midway, left=3pt]  {$0$} (d1);
  \draw[tree edge, color zero] (r)  -- node[edge label, pos=.52, left=2pt]  {$0$} (c2);
  \draw[tree edge, color zero] (c2) -- node[edge label, midway, left=3pt]  {$0$} (d2);
  \draw[tree edge, color one]  (r)  -- node[edge label, pos=.52, right=2pt] {$1$} (c3);
  \draw[tree edge, color zero] (c3) -- node[edge label, midway, left=3pt]  {$0$} (d3);
  \draw[tree edge, color one]  (r)  -- node[edge label, pos=.50, right=2pt] {$1$} (c4);
  \draw[tree edge, color zero] (c4) -- node[edge label, midway, left=3pt]  {$0$} (d4);

  \foreach \v in {c1,d1,c2,d2,c3,d3,c4,d4} \node[vertex] at (\v) {};
  \DrawRoot{r}
  \node[subtree label] at (-1.175,-2.15) {$\mathcal{P}=\{B,B\}$};
  \node[subtree label] at ( 1.175,-2.15) {$\mathcal{Q}=\{B,B\}$};
  \node[subtree label] at ( 0.000,-2.65) {$T$};

  \draw[arr style] (2.40,-0.95) -- node[above=3pt, edge label] {$\psi$} (3.65,-0.95);

  \begin{scope}[xshift=4.85cm]
    \coordinate (ar)  at ( 0.00, 0.00);
    \coordinate (ap1) at (-0.60,-0.90);
    \coordinate (ap2) at (-0.60,-1.70);
    \coordinate (an)  at ( 0.60,-0.90);

    \draw[tree edge, color zero] (ar)  -- node[edge label, pos=.52, left=2pt]  {$0$} (ap1);
    \draw[tree edge, color zero] (ap1) -- node[edge label, midway, left=3pt]  {$0$} (ap2);
    \draw[tree edge, color one]  (ar)  -- node[edge label, pos=.52, right=2pt] {$1$} (an);

    \foreach \v in {ap1,ap2,an} \node[vertex] at (\v) {};
    \DrawRoot{ar}

    \foreach \x/\j in {1.85/1, 2.95/2}{
      \coordinate (qr\j) at (\x, 0.00);
      \coordinate (qc\j) at (\x,-0.90);
      \draw[tree edge, color zero] (qr\j) -- node[edge label, midway, left=3pt] {$0$} (qc\j);
      \node[vertex] at (qc\j) {};
      \DrawRoot{qr\j}
    }
    \node[subtree label] at (0.00,-2.15) {$\phi_2(\mathcal{P})$};
    \node[subtree label] at (2.40,-2.15) {$\mathcal{Q}=\{B,B\}$};
    \node[subtree label] at (1.20,-2.65) {$(1,\{\phi_2(\mathcal{P}),B,B\})$};
  \end{scope}
\end{tikzpicture}
\end{center}
The output components have $4,2,2$ vertices. Hence $\phi_2(\mathcal P)$ is the unique largest component, even though $p=q$. Then \(\mathcal T^1(\phi_2(\mathcal P))\) is a single vertex, and \(\mathcal T^0(\phi_2(\mathcal P))\) is a copy of $B$. The inverse construction for $\phi_2$ therefore recovers $\mathcal P=\{B,B\}$, while the two remaining components form $\mathcal Q$. The input has nine vertices and the output forest has eight.
\end{example}

In the remainder of this section, we consider a correspondence between locally \(m\)-colored rooted trees and rooted connected block graphs, which will be used for the asymptotic analysis in the next section.

A \emph{rooted block graph} is a rooted graph, each of whose blocks (biconnected components) is a complete graph. 
Table \ref{tab:locally-colored-trees-block-graphs} illustrates the correspondence for $m=3$ and $n=2, 3, 4$.

\newcommand{\LCentry}[1]{%
  \begin{minipage}[t]{3.2cm}
    \centering
    #1\vspace*{6pt}
  \end{minipage}%
}

\newcommand{\LCtwo}{%
\begin{tikzpicture}[baseline=-.6ex, scale=0.68]
  \coordinate (r) at (0,0);
  \coordinate (a) at (0,-0.95);
  \draw[tree edge, color zero] (r) -- node[edge label, midway, left=2.5pt] {$0$} (a);
  \node[vertex] at (a) {};
  \DrawRoot{r}

  \draw[biarr style] (0.50,-0.47) -- (1.25,-0.47);

  \coordinate (R) at (1.75,0);
  \coordinate (A) at (1.75,-0.95);
  \draw[tree edge, color zero] (R) -- (A);
  \node[vertex] at (A) {};
  \DrawRoot{R}
\end{tikzpicture}%
}

\newcommand{\LCthreeA}{%
\begin{tikzpicture}[baseline=-.6ex, scale=0.68]
  \coordinate (r) at (0,0);
  \coordinate (a) at (-0.52,-0.95);
  \coordinate (b) at ( 0.52,-0.95);
  \draw[tree edge, color zero] (r) -- node[edge label, pos=.52, left=2pt]  {$0$} (a);
  \draw[tree edge, color zero] (r) -- node[edge label, pos=.52, right=2pt] {$0$} (b);
  \node[vertex] at (a) {};
  \node[vertex] at (b) {};
  \DrawRoot{r}

  \draw[biarr style] (0.85,-0.47) -- (1.55,-0.47);

  \coordinate (R) at (2.40,0);
  \coordinate (A) at (1.88,-0.95);
  \coordinate (B) at (2.92,-0.95);
  \draw[tree edge, color zero] (R) -- (A) -- (B) -- (R);
  \node[vertex] at (A) {};
  \node[vertex] at (B) {};
  \DrawRoot{R}
\end{tikzpicture}%
}

\newcommand{\LCthreeB}{%
\begin{tikzpicture}[baseline=-.6ex, scale=0.68]
  \coordinate (r) at (0,0);
  \coordinate (a) at (0,-0.80);
  \coordinate (b) at (0,-1.60);
  \draw[tree edge, color zero] (r) -- node[edge label, midway, left=2.5pt] {$0$} (a);
  \draw[tree edge, color zero] (a) -- node[edge label, midway, left=2.5pt] {$0$} (b);
  \node[vertex] at (a) {};
  \node[vertex] at (b) {};
  \DrawRoot{r}

  \draw[biarr style] (0.50,-0.80) -- (1.25,-0.80);

  \coordinate (R) at (1.75,0);
  \coordinate (A) at (1.75,-0.80);
  \coordinate (B) at (1.75,-1.60);
  \draw[tree edge, color zero] (R) -- (A) -- (B);
  \node[vertex] at (A) {};
  \node[vertex] at (B) {};
  \DrawRoot{R}
\end{tikzpicture}%
}

\newcommand{\LCthreeC}{%
\begin{tikzpicture}[baseline=-.6ex, scale=0.68]
  \coordinate (r) at (0,0);
  \coordinate (a) at (-0.52,-0.95);
  \coordinate (b) at ( 0.52,-0.95);
  \draw[tree edge, color zero] (r) -- node[edge label, pos=.52, left=2pt]  {$0$} (a);
  \draw[tree edge, color one]  (r) -- node[edge label, pos=.52, right=2pt] {$1$} (b);
  \node[vertex] at (a) {};
  \node[vertex] at (b) {};
  \DrawRoot{r}

  \draw[biarr style] (0.85,-0.47) -- (1.55,-0.47);

  \coordinate (R) at (2.40,0);
  \coordinate (A) at (1.88,-0.95);
  \coordinate (B) at (2.92,-0.95);
  \draw[tree edge, color zero] (R) -- (A);
  \draw[tree edge, color zero] (R) -- (B);
  \node[vertex] at (A) {};
  \node[vertex] at (B) {};
  \DrawRoot{R}
\end{tikzpicture}%
}

\newcommand{\LCfourA}{%
\begin{tikzpicture}[baseline=-.6ex, scale=0.62]
  \coordinate (r) at (0,0);
  \coordinate (a) at (-0.75,-1.00);
  \coordinate (b) at ( 0.00,-1.18);
  \coordinate (c) at ( 0.75,-1.00);
  \draw[tree edge, color zero] (r) -- node[edge label, pos=.50, left=1.5pt]  {$0$} (a);
  \draw[tree edge, color zero] (r) -- node[edge label, pos=.53, left=1.5pt]  {$0$} (b);
  \draw[tree edge, color zero] (r) -- node[edge label, pos=.50, right=1.5pt] {$0$} (c);
  \foreach \v in {a,b,c} \node[vertex] at (\v) {};
  \DrawRoot{r}

  \draw[biarr style] (1.02,-0.55) -- (1.68,-0.55);

  \coordinate (R) at (2.65,0);
  \coordinate (A) at (1.90,-1.00);
  \coordinate (B) at (2.65,-1.18);
  \coordinate (C) at (3.40,-1.00);
  \draw[tree edge, color zero] (R) -- (A) -- (B) -- (C) -- (R);
  \draw[tree edge, color zero] (R) -- (B);
  \draw[tree edge, color zero] (A) -- (C);
  \foreach \v in {A,B,C} \node[vertex] at (\v) {};
  \DrawRoot{R}
\end{tikzpicture}%
}

\newcommand{\LCfourB}{%
\begin{tikzpicture}[baseline=-.6ex, scale=0.62]
  \coordinate (r) at (0,0);
  \coordinate (a) at (-0.75,-1.00);
  \coordinate (b) at ( 0.00,-1.18);
  \coordinate (c) at ( 0.75,-1.00);
  \draw[tree edge, color zero] (r) -- node[edge label, pos=.50, left=1.5pt]  {$0$} (a);
  \draw[tree edge, color zero] (r) -- node[edge label, pos=.53, left=1.5pt]  {$0$} (b);
  \draw[tree edge, color one]  (r) -- node[edge label, pos=.50, right=1.5pt] {$1$} (c);
  \foreach \v in {a,b,c} \node[vertex] at (\v) {};
  \DrawRoot{r}

  \draw[biarr style] (1.02,-0.55) -- (1.68,-0.55);

  \coordinate (R) at (2.65,0);
  \coordinate (A) at (1.90,-1.00);
  \coordinate (B) at (2.65,-1.18);
  \coordinate (C) at (3.40,-1.00);
  \draw[tree edge, color zero] (R) -- (A) -- (B) -- (R);
  \draw[tree edge, color zero] (R) -- (C);
  \foreach \v in {A,B,C} \node[vertex] at (\v) {};
  \DrawRoot{R}
\end{tikzpicture}%
}

\newcommand{\LCfourC}{%
\begin{tikzpicture}[baseline=-.6ex, scale=0.62]
  \coordinate (r) at (0,0);
  \coordinate (a) at (-0.75,-1.00);
  \coordinate (b) at ( 0.00,-1.18);
  \coordinate (c) at ( 0.75,-1.00);
  \draw[tree edge, color zero] (r) -- node[edge label, pos=.50, left=1.5pt]  {$0$} (a);
  \draw[tree edge, color one]  (r) -- node[edge label, pos=.53, left=1.5pt]  {$1$} (b);
  \draw[tree edge, color two]  (r) -- node[edge label, pos=.50, right=1.5pt] {$2$} (c);
  \foreach \v in {a,b,c} \node[vertex] at (\v) {};
  \DrawRoot{r}

  \draw[biarr style] (1.02,-0.55) -- (1.68,-0.55);

  \coordinate (R) at (2.65,0);
  \coordinate (A) at (1.90,-1.00);
  \coordinate (B) at (2.65,-1.18);
  \coordinate (C) at (3.40,-1.00);
  \draw[tree edge, color zero] (R) -- (A);
  \draw[tree edge, color zero] (R) -- (B);
  \draw[tree edge, color zero] (R) -- (C);
  \foreach \v in {A,B,C} \node[vertex] at (\v) {};
  \DrawRoot{R}
\end{tikzpicture}%
}

\newcommand{\LCfourD}{%
\begin{tikzpicture}[baseline=-.6ex, scale=0.62]
  \coordinate (r) at (0,0);
  \coordinate (a) at (-0.58,-0.90);
  \coordinate (b) at ( 0.58,-0.90);
  \coordinate (c) at (-0.58,-1.80);
  \draw[tree edge, color zero] (r) -- node[edge label, pos=.52, left=2pt]  {$0$} (a);
  \draw[tree edge, color zero] (r) -- node[edge label, pos=.52, right=2pt] {$0$} (b);
  \draw[tree edge, color zero] (a) -- node[edge label, midway, left=2.5pt]  {$0$} (c);
  \foreach \v in {a,b,c} \node[vertex] at (\v) {};
  \DrawRoot{r}

  \draw[biarr style] (0.95,-0.90) -- (1.65,-0.90);

  \coordinate (R) at (2.60,0);
  \coordinate (A) at (2.02,-0.90);
  \coordinate (B) at (3.18,-0.90);
  \coordinate (C) at (2.02,-1.80);
  \draw[tree edge, color zero] (R) -- (A) -- (B) -- (R);
  \draw[tree edge, color zero] (A) -- (C);
  \foreach \v in {A,B,C} \node[vertex] at (\v) {};
  \DrawRoot{R}
\end{tikzpicture}%
}

\newcommand{\LCfourE}{%
\begin{tikzpicture}[baseline=-.6ex, scale=0.62]
  \coordinate (r) at (0,0);
  \coordinate (a) at (-0.58,-0.90);
  \coordinate (b) at ( 0.58,-0.90);
  \coordinate (c) at (-0.58,-1.80);
  \draw[tree edge, color zero] (r) -- node[edge label, pos=.52, left=2pt]  {$0$} (a);
  \draw[tree edge, color one]  (r) -- node[edge label, pos=.52, right=2pt] {$1$} (b);
  \draw[tree edge, color zero] (a) -- node[edge label, midway, left=2.5pt]  {$0$} (c);
  \foreach \v in {a,b,c} \node[vertex] at (\v) {};
  \DrawRoot{r}

  \draw[biarr style] (0.95,-0.90) -- (1.65,-0.90);

  \coordinate (R) at (2.60,0);
  \coordinate (A) at (2.02,-0.90);
  \coordinate (B) at (3.18,-0.90);
  \coordinate (C) at (2.02,-1.80);
  \draw[tree edge, color zero] (R) -- (A);
  \draw[tree edge, color zero] (R) -- (B);
  \draw[tree edge, color zero] (A) -- (C);
  \foreach \v in {A,B,C} \node[vertex] at (\v) {};
  \DrawRoot{R}
\end{tikzpicture}%
}

\newcommand{\LCfourF}{%
\begin{tikzpicture}[baseline=-.6ex, scale=0.62]
  \coordinate (r) at (0,0);
  \coordinate (a) at (0,-0.62);
  \coordinate (b) at (0,-1.24);
  \coordinate (c) at (0,-1.86);
  \draw[tree edge, color zero] (r) -- node[edge label, midway, left=2.5pt] {$0$} (a);
  \draw[tree edge, color zero] (a) -- node[edge label, midway, left=2.5pt] {$0$} (b);
  \draw[tree edge, color zero] (b) -- node[edge label, midway, left=2.5pt] {$0$} (c);
  \foreach \v in {a,b,c} \node[vertex] at (\v) {};
  \DrawRoot{r}

  \draw[biarr style] (0.55,-0.93) -- (1.25,-0.93);

  \coordinate (R) at (1.80,0);
  \coordinate (A) at (1.80,-0.62);
  \coordinate (B) at (1.80,-1.24);
  \coordinate (C) at (1.80,-1.86);
  \draw[tree edge, color zero] (R) -- (A) -- (B) -- (C);
  \foreach \v in {A,B,C} \node[vertex] at (\v) {};
  \DrawRoot{R}
\end{tikzpicture}%
}

\newcommand{\LCfourG}{%
\begin{tikzpicture}[baseline=-.6ex, scale=0.62]
  \coordinate (r) at (0,0);
  \coordinate (a) at (0,-0.80);
  \coordinate (b) at (-0.58,-1.75);
  \coordinate (c) at ( 0.58,-1.75);
  \draw[tree edge, color zero] (r) -- node[edge label, midway, left=2.5pt]  {$0$} (a);
  \draw[tree edge, color zero] (a) -- node[edge label, pos=.52, left=2pt]  {$0$} (b);
  \draw[tree edge, color zero] (a) -- node[edge label, pos=.52, right=2pt] {$0$} (c);
  \foreach \v in {a,b,c} \node[vertex] at (\v) {};
  \DrawRoot{r}

  \draw[biarr style] (0.95,-0.90) -- (1.65,-0.90);

  \coordinate (R) at (2.45,0);
  \coordinate (A) at (2.45,-0.80);
  \coordinate (B) at (1.87,-1.75);
  \coordinate (C) at (3.03,-1.75);
  \draw[tree edge, color zero] (R) -- (A);
  \draw[tree edge, color zero] (A) -- (B) -- (C) -- (A);
  \foreach \v in {A,B,C} \node[vertex] at (\v) {};
  \DrawRoot{R}
\end{tikzpicture}%
}

\newcommand{\LCfourH}{%
\begin{tikzpicture}[baseline=-.6ex, scale=0.62]
  \coordinate (r) at (0,0);
  \coordinate (a) at (0,-0.80);
  \coordinate (b) at (-0.58,-1.75);
  \coordinate (c) at ( 0.58,-1.75);
  \draw[tree edge, color zero] (r) -- node[edge label, midway, left=2.5pt]  {$0$} (a);
  \draw[tree edge, color zero] (a) -- node[edge label, pos=.52, left=2pt]  {$0$} (b);
  \draw[tree edge, color one]  (a) -- node[edge label, pos=.52, right=2pt] {$1$} (c);
  \foreach \v in {a,b,c} \node[vertex] at (\v) {};
  \DrawRoot{r}

  \draw[biarr style] (0.95,-0.90) -- (1.65,-0.90);

  \coordinate (R) at (2.45,0);
  \coordinate (A) at (2.45,-0.80);
  \coordinate (B) at (1.87,-1.75);
  \coordinate (C) at (3.03,-1.75);
  \draw[tree edge, color zero] (R) -- (A);
  \draw[tree edge, color zero] (A) -- (B);
  \draw[tree edge, color zero] (A) -- (C);
  \foreach \v in {A,B,C} \node[vertex] at (\v) {};
  \DrawRoot{R}
\end{tikzpicture}%
}

\begin{table}
\centering
\renewcommand{\arraystretch}{1.35}
\setlength{\tabcolsep}{4pt}

\begin{tabular}{c|>{\centering\arraybackslash}p{0.86\textwidth}}
\hline

\(n=2\)
&
\begin{tabular}{c}
\LCentry{\LCtwo}
\end{tabular}
\\
\hline

\(n=3\)
&
\begin{tabular}{ccc}
\LCentry{\LCthreeA}
&
\LCentry{\LCthreeB}
&
\LCentry{\LCthreeC}
\end{tabular}
\\
\hline

\(n=4\)
&
\begin{tabular}{cccc}
\LCentry{\LCfourA}
&
\LCentry{\LCfourB}
&
\LCentry{\LCfourC}
&
\LCentry{\LCfourD}
\\[14pt]
\LCentry{\LCfourE}
&
\LCentry{\LCfourF}
&
\LCentry{\LCfourG}
&
\LCentry{\LCfourH}
\end{tabular}
\\
\hline
\end{tabular}

\medskip
\caption{
The correspondence between locally $3$-colored rooted trees and rooted connected block graphs for \(n\leq4\). Children joined to the same
parent by edges of the same local color form, together with their parent, a complete block.
}
\label{tab:locally-colored-trees-block-graphs}
\end{table}

\begin{proposition}\label{prop:limit_c}
Let $m$ be a positive integer. For \(n\leq m+1\), there is a bijective correspondence between \(\LT_n^{(m)}\) and the set of rooted connected block graphs with \(n\) vertices.
\end{proposition}
\begin{proof}
Let \(T\) be a locally \(m\)-colored rooted tree. Up to a local color permutation at a vertex \(v\), the colorings of the edges from \(v\) to its children is determined by the partition \(\Pi_v\) of the children into color classes, with \(|\Pi_v|\leq m.\) For each \(A\in\Pi_v\), replace the edges from \(v\) to the vertices of \(A\) by the complete graph on \(\{v\}\cup A.\) The resulting graph is a rooted connected block graph, whose blocks are exactly the sets \(\{v\}\cup A\).

Conversely, let \(G\) be a rooted connected block graph with the root \(v_0\). For each block \(B\), let \(v_B\) be the unique vertex of \(B\) closest to \(v_0\). Declare every vertex of \(B\setminus\{v_B\}\) to be a child of \(v_B\), and put these children in a single part of the partition at \(v_B\). This recovers a rooted tree together with partitions \(\Pi_v\) satisfying \(|\Pi_v|\leq m.\) The two constructions are clearly inverse to each other and compatible with isomorphisms.

Finally, a vertex of a rooted tree on \(n\) vertices has at most \(n-1\) children, so every partition \(\Pi_v\) has at most \(n-1\) parts. Hence the bound \(|\Pi_v|\leq m\) is vacuous for \(m\geq n-1\), and therefore the bijective correspondence holds for \(n\leq m+1\).
\end{proof}

\section{Generating functions and asymptotics}
\label{sec:asymptotics}

In this section, we give the generating functions of $f^{(m)}_n$ and $t^{(m)}_n$ and derive their asymptotics, from which we deduce the log-convexity of $\{f^{(m)}_n\}$ and $\{t^{(m)}_n\}$ for sufficiently large $n$.   

We first recall the case $m=2$, which corresponds to signed rooted forests and trees in~\cite[Section~4]{CLMP2}. The generating functions $G^F_2(x) := \sum_{n \geq 0} f^{(2)}_n x^n$ and $G^T_2(x) := \sum_{n \geq 1} t^{(2)}_n x^n$ satisfy
\begin{align*}
    G^F_2(x) = \exp\left( \sum_{k \ge 1} \frac{x^k}{2k} \left(G^F_2(x^k)^2+G^F_2(x^{2k})\right) \right) \quad \text{and} \quad
    G^T_2(x) = \frac{x}{2} \left(G^F_2(x)^2+G^F_2(x^2)\right).
\end{align*}

We now derive the generating functions for $m \geq 2$. Since every locally $m$-colored rooted forest in $\LF_n^{(m)}$ decomposes uniquely into a multiset of locally $m$-colored rooted trees, the Euler transform yields
\[
    G^F_m(x) := \sum_{n \geq 0} f^{(m)}_n x^n = \prod_{k\ge 1} (1 - x^k)^{-t^{(m)}_k} = \exp\left( \sum_{k\ge 1} \frac{G^T_m(x^k)}{k}\right).
\]
On the other hand, as shown in Section~\ref{sec:orders}, an equivalence class $[T] \in \LT_n^{(m)}$ is uniquely determined by the multiset of $m$ equivalence classes $\{[\mathcal{T}^0(T)], \dots, [\mathcal{T}^{m-1}(T)]\}$ of locally $m$-colored rooted forests attached to the root $v_0$ by edges of colors $0, \dots, m-1$, respectively, because local color permutations at $v_0$ act as the symmetric group $\mathfrak{S}_m$ on these $m$ forests. Applying Pólya's Enumeration Theorem 
to assign an element of $\LF^{(m)}$ to each of the $m$ color slots under the $\mathfrak{S}_m$-action, and multiplying by $x$ to account for the root vertex $v_0$, we obtain
\[
    G^T_m(x) := \sum_{n \geq 1} t^{(m)}_n x^n = x Z\left(\mathfrak{S}_m; G^F_m(x), \dots, G^F_m(x^m)\right),
\]
where $Z\left(\mathfrak{S}_m; a_1, \dots, a_m\right)$ denotes the cycle index of the symmetric group $\mathfrak{S}_m$, defined by
\[
    Z(\mathfrak{S}_m; a_1, \dots, a_m) = \frac{1}{m!} \sum_{j_1 + 2j_2 + \cdots + mj_m = m} \frac{m!}{1^{j_1} j_1! \, 2^{j_2} j_2! \cdots m^{j_m} j_m!} a_1^{j_1} a_2^{j_2} \cdots a_m^{j_m}.
\]

In particular, when $m=3$, the generating functions for $f_n^{(3)}$ and $t_n^{(3)}$ are
\begin{align*}
    G^F_3(x) &= \sum_{n \geq 0} f^{(3)}_n x^n =
    \exp\left( \sum_{k\ge1} \frac{x^k}{6k} \left(G^F_3(x^k)^3 + 3G^F_3(x^{2k}) G^F_3(x^k) + 2 G^F_3(x^{3k})\right) \right)\\
    &=1 + x + 2 x^2 + 5 x^3 + 14 x^4 + 41 x^5 + 129 x^6 + 421 x^7 + 
 1418 x^8 + 4891 x^9 + \cdots, \\
    G^T_3(x) &= \sum_{n \geq 1} t^{(3)}_n x^n = \frac{x}{6} \left(G^F_3(x)^3 + 3G^F_3(x^{2}) G^F_3(x) + 2 G^F_3(x^{3})\right)\\
    &=x + x^2 + 3 x^3 + 8 x^4 + 24 x^5 + 73 x^6 + 241 x^7 + 801 x^8 + 
 2760 x^9  + \cdots.
\end{align*}

Next, we derive the asymptotics of $f^{(m)}_n$ and $t^{(m)}_n$ as $n \to \infty$.
\begin{theorem}\label{thm;asym}
    Let $m $ be a positive integer. As $n \to \infty$, we have 
    \begin{align*}
	   f^{(m)}_{n} &= c^{(m)}_{f}\rho_m^{-n}n^{-3/2}\left( 1 + O\left(n^{-1}\right) \right),\\
	   t^{(m)}_{n} &= c^{(m)}_{t}\rho_m^{-n}n^{-3/2}\left( 1 + O\left(n^{-1}\right) \right),
    \end{align*}
    where $\rho_m$ is given by 
    \[
        \rho_m G^F_m(\rho_m) Z\left(\mathfrak{S}_{m-1}; G^F_m(\rho_m), \dots, G^F_m(\rho_m^{m-1})\right) = 1,
    \]
    $c^{(m)}_f$ is defined in \eqref{eq:cf}, and $c^{(m)}_f= G^F_m(\rho_m)c^{(m)}_t$.
\end{theorem}
\begin{proof}
Let $\rho_m$ be the radius of convergence of $G^F_m(x)$. First, from $f_n^{(m)}\geq 1$, we have $0 \leq \rho_m \leq 1$.
If we consider the ordered version of generating functions, we find
\[
    G^{\tilde{F}}_m(x) = \frac1{1-G^{\tilde{T}}_m(x)},\quad G^{\tilde{T}}_m(x) = x G^{\tilde{F}}_m(x)^m,
\]
and have $f^{(m)}_n \leq \tilde{f}^{(m)}_n$ and $t^{(m)}_n \leq \tilde{t}^{(m)}_n$, where $G^{\tilde{F}}_m(x)=\sum_{n\ge 0} \tilde{f}^{(m)}_n x^n$ and $G^{\tilde{T}}_m(x)=\sum_{n\ge 0} \tilde{t}^{(m)}_n x^n$.
Thus, applying \cite[Theorem VI.6]{AC} to 
\[
    G^{\tilde{F}}_m(x) = \frac{1}{1-xG^{\tilde{F}}_m(x)^m},
\]
the radius of convergence of $G^{\tilde{F}}_m(x)$ is $\frac{m^m}{(m+1)^{m+1}}$, which implies
\[
    \rho_m \geq \frac{m^m}{(m+1)^{m+1}}>0.
\]
Since $G^F_m(x) \geq \exp\left(\frac{x}{m!} G^F_m(x)^m\right)$ for $0<x<\rho_m$, we have
\[
	\frac{G^F_m(x)^m}{\log G^F_m(x)^m} \leq \frac{(m-1)!}x,
\]
which implies that $G^F_m(\rho_m)$ is finite. Since $f_n^{(m)} \geq 1$ for all $n \geq 0$, the series $G^F_m(1)$ diverges, whereas $G^F_m(\rho_m) < \infty$. Hence $\rho_m < 1$, and consequently $G^F_m(x^k)$ with $k \geq 2$ is analytic for $|x|\leq \rho_m +\varepsilon$ for sufficiently small $\varepsilon>0$. $G^F_m(x)-1$ is the solution to the functional equation $y=H(x,y)$, where 
\[
	H(x, y):= \exp\Big[ x Z\left(\mathfrak{S}_m; y+1, G^F_m(x^2), \dots, G^F_m(x^{m-1}), G^F_m(x^m)\right) + R(x) \Big] -1
\]
and
\[
	R(x) := \sum_{k \ge 2} \frac{G^T_m(x^k)}{k}.
\]
Here, $R(x)$ is analytic in $|x|\leq \rho_m+\varepsilon$. 

First, we note that
\[
    \frac{\partial}{\partial a_1}Z\left(\mathfrak{S}_m; a_1, \dots, a_{m-1}, a_m\right) = Z\left(\mathfrak{S}_{m-1}; a_1, \dots, a_{m-1}\right).
\]
Since the singularity $x=\rho_m$ and $y=G^F_m(\rho_m)-1$ satisfy the system arising from $y = H(x,y)$ and $H_y(\rho_m, G^F_m(\rho_m)-1) = 1$,
\begin{align*}
	\log (y+1) &= x Z\left(\mathfrak{S}_m; y+1, G^F_m(x^2), \dots, G^F_m(x^{m-1}), G^F_m(x^m)\right) + R(x),\\
	\frac1{y+1} &= x Z\left(\mathfrak{S}_{m-1}; y+1, G^F_m(x^2), \dots, G^F_m(x^{m-1})\right),
\end{align*}
and the conditions $H_x(\rho_m, G^F_m(\rho_m)-1) \neq 0$ and $H_{yy}(\rho_m, G^F_m(\rho_m)-1) \neq 0$ hold, by \cite[Theorem~10]{D} or \cite[Theorem VII.3]{AC}, $G^F_m(x)$ has a square-root singular expansion of the form
\[
    G^F_m(x) = G^F_m(\rho_m) - \sqrt{\frac{2\rho_m H_x(\rho_m, G^F_m(\rho_m)-1)}{H_{yy}(\rho_m, G^F_m(\rho_m)-1)}}\sqrt{1-\frac{x}{\rho_m}} + O\!\left(1-\frac{x}{\rho_m}\right)
\]
as $x \to \rho_m$.
Moreover, we obtain the asymptotic
\[
	f_{n}^{(m)} = c_{f}^{(m)}\rho_m^{-n}n^{-3/2} \left( 1+ O\!\left(n^{-1}\right)\right),
\]
where 
\[
    \rho_m G^F_m(\rho_m) Z\left(\mathfrak{S}_{m-1}; G^F_m(\rho_m), \dots, G^F_m(\rho_m^{m-1})\right) = 1
\]
and
\begin{equation}\label{eq:cf}
    c_f^{(m)}= \sqrt{\frac{\rho_m H_x(\rho_m, G^F_m(\rho_m)-1)}{2 \pi H_{yy}(\rho_m, G^F_m(\rho_m)-1)}}. 
\end{equation}

Next, we consider $G^T_m(x) = x Z\left(\mathfrak{S}_m; G^F_m(x), \dots, G^F_m(x^m)\right)$.
Since the term $G^F_m(x^k)$ is analytic in $|x|\leq \rho_m$ for $k\ge 2$, the dominant singular behavior of $G^T_m(x)$ comes from the term $G^F_m(x)^m$. Thus, $G^T_m(x)$ has the same dominant singularity $\rho_m$. 
Since $R(x)$ is analytic at $x=\rho_m$ and $\log G^F_m(x) = \sum_{k=1}^\infty \frac{G^T_m(x^k)}{k} = G^T_m(x) + R(x)$, we find that 
\begin{align*}
    G^T_m(x) &= \log \left( G^F_m(\rho_m) - 2\sqrt{\pi} c_f^{(m)} \sqrt{1-\frac{x}{\rho_m}} + O\left(1-\frac{x}{\rho_m}\right)\right) - R(x) \\
    &= \log G^F_m(\rho_m) - R(\rho_m) - 2\sqrt{\pi}\frac{c_f^{(m)}}{G^F_m(\rho_m)}\sqrt{1-\frac{x}{\rho_m}} + O\left(1-\frac{x}{\rho_m}\right),
\end{align*}
which gives the desired asymptotic of $t_n^{(m)}$ with $c_t^{(m)}=\frac{c_f^{(m)}}{G^F_m(\rho_m)}$.
\end{proof}

Table \ref{tab:numerical values} shows numerical values of $\rho_m$, $G^F_m(\rho_m)$, $c_f^{(m)}$, and $c_t^{(m)}$ up to $m=10$. As a corollary, we prove the log-convexity of $\{t_n^{(m)}\}$ and $\{f_n^{(m)}\}$ for sufficiently large $n$.
\begin{table}
\centering
\begin{tabular}{c|cccc}
\hline
$m$ & $\rho_m$ & $G^F_m(\rho_m)$ & $c_f^{(m)}$ & $c_t^{(m)}$ \\
\hline
1  & 0.3383218569 & 2.9557652857 & 1.3003121247 & 0.4399240126 \\ 
2  & 0.2563752482 & 1.9749765943 & 0.4861961460 & 0.2461781813 \\
3  & 0.2426891026 & 1.8442763971 & 0.3876322951 & 0.2101812373 \\
4  & 0.2396423305 & 1.8143984415 & 0.3646489713 & 0.2009751348 \\
5  & 0.2389158464 & 1.8068974444 & 0.3587494004 & 0.1985444174 \\
6  & 0.2387408798 & 1.8050223353 & 0.3572827827 & 0.1979381505 \\
7  & 0.2386988615 & 1.8045628240 & 0.3569369174 & 0.1977968917 \\
8  & 0.2386888036 & 1.8044518161 & 0.3568587119 & 0.1977657196 \\
9  & 0.2386864003 & 1.8044251933 & 0.3568415245 & 0.1977591124 \\
10 & 0.2386858264 & 1.8044188279 & 0.3568378227 & 0.1977577584 \\
\hline
\end{tabular}
\medskip
\caption{Numerical values of $\rho_m$, $G^F_m(\rho_m)$, $c_f^{(m)}$, and $c_t^{(m)}$}
\label{tab:numerical values}
\end{table}

\begin{proof}[Proof of Theorem~\ref{thm:B}]
It follows by applying coefficient transfer through the term of exponent
\(5/2\) in the square-root expansion from the proof of Theorem~\ref{thm;asym} that 
\[
    f_{n-1}^{(m)}f_{n+1}^{(m)}-\left(f_{n}^{(m)}\right)^2 = \frac32 \left(c^{(m)}_{f}\right)^2 \rho_m^{-2n}n^{-5}\left( 1 + O\left(n^{-1}\right) \right) >0
\]
for sufficiently large $n$.
The same argument applies to $\{t_n^{(m)}\}$, which completes the proof.
\end{proof}

Finally, we examine the limiting behavior as $m \to \infty$. Let $c_n$ be the number of rooted connected block graphs on $n$ vertices 
(OEIS A007563), and let $s_n$ be the number of multisets of rooted connected block graphs on $n$ vertices in total, counted up to isomorphism (OEIS A035052), with $s_0 := 1$. By Proposition~\ref{prop:limit_c}, we have $t_n^{(m)} = c_n$ for all $m \geq n-1$, and hence
\[
    \lim_{m \to \infty} t^{(m)}_n = c_n
\]
for every $n \geq 1$. Since each forest in $\LF_n^{(m)}$ (respectively, each forest of rooted block graphs) decomposes uniquely into a multiset of connected components of sizes at most $n$, it follows immediately from the Euler transform that $f_n^{(m)} = s_n$ for all $m \geq n-1$, and therefore
\[
    \lim_{m \to \infty} f^{(m)}_n = s_n
\]
for every $n \geq 0$. By~\cite[Corollary on p.107]{HP}, the generating functions
\[
    C(x) := \sum_{n \geq 1} c_n x^n \qquad \text{and} \qquad S(x) := \sum_{n \geq 0} s_n x^n
\]
satisfy the functional equations
\[
    S(x) = \exp\left( \sum_{k\ge 1} \frac{C(x^k)}{k} \right) 
    \qquad\text{and}\qquad
    C(x) = x \exp\left(\sum_{\ell\ge 1}\frac{S(x^\ell)-1}{\ell}\right). 
\]
Furthermore, similarly as in the proof of Theorem~\ref{thm;asym}, the radius of convergence $\rho$ of $S(x)$ and $C(x)$ is determined by the singularity system
\[
    \rho S(\rho) \exp\left(\sum_{\ell\ge 1} \frac{S(\rho^\ell)-1}{\ell}\right) = 1,
\]
which yields the numerical values
\[
    \rho \approx 0.238685646455195 \qquad \text{and} \qquad S(\rho) \approx 1.804416831034591.
\]
Since the sequences $\{f_n^{(m)}\}_{m \geq 1}$ are non-decreasing in $m$ and bounded above by $s_n$, we have $G^F_m(x) \leq S(x)$ for $0 \leq x < \rho$, so $\rho_m \geq \rho$ for all $m \geq 1$, and $\{\rho_m\}_{m \geq 1}$ is non-increasing. Thus, the limit $\rho_\infty := \lim_{m \to \infty} \rho_m \geq \rho$ exists. 
Since the multiset consisting of \(m-1\) empty forests contributes \(1\)
to the factor \(Z\) in the characteristic equation, we have
\(G_m^F(\rho_m)\leq 1/\rho_m\leq 1/\rho\).
For any $0 \leq x < \rho_\infty$, we have $x < \rho_m$ for all sufficiently large $m$, and hence $G_m^F(x)\leq 1/\rho$ for such $m$. Since $f_n^{(m)}=s_n$ for $m\geq n-1$, the monotone convergence theorem yields $S(x)=\lim_{m\to\infty} G^F_m(x) \leq \frac{1}{\rho}$, which implies $\rho_\infty = \rho$. 
Adding copies of the empty forest as needed, the generating function
\[
    Z\bigl(\mathfrak S_{m-1};
      G_m^F(x),\ldots,G_m^F(x^{m-1})\bigr)
\]
counts multisets of exactly \(m-1\) forests, including empty forests. As $m$ increases, these exhaust all finite multisets of nonempty
forests of rooted connected block graphs. Thus, by monotone convergence,
\[
    \lim_{m\to\infty}
    Z\bigl(\mathfrak S_{m-1};G_m^F(\rho),\ldots,G_m^F(\rho^{m-1})\bigr)
    =\exp\left(\sum_{k\geq1}\frac{S(\rho^k)-1}{k}\right)
    =\frac{1}{\rho S(\rho)}.
\]
Since $\rho_m\geq\rho$, the characteristic equation gives
\[
    G_m^F(\rho)\leq G_m^F(\rho_m)\leq
    \frac{1}{\rho_m Z\bigl(\mathfrak S_{m-1};
      G_m^F(\rho),\ldots,G_m^F(\rho^{m-1})\bigr)}.
\]
Both bounds tend to $S(\rho)$, so $G_m^F(\rho_m)\to S(\rho)$.

From Theorem~\ref{thm;asym}, the asymptotic ratio of $t_n^{(m)}$ to $f_{n-1}^{(m)}$ is given by
\[
    \lim_{n \to \infty} \frac{t^{(m)}_n}{f^{(m)}_{n-1}} = \frac{c^{(m)}_t}{c^{(m)}_f \rho_m} = \frac{1}{\rho_m G^F_m(\rho_m)}.
\]
In contrast to the case $m=2$ in Theorem~\ref{thm:A} (2) (where $\frac{1}{\rho_2 G^F_2(\rho_2)} \approx 1.97498 < 2$), Table~\ref{tab:numerical values} and the limiting value
\[
    \lim_{m \to \infty} \frac{1}{\rho_m G^F_m(\rho_m)} = \frac{1}{\rho S(\rho)} \approx 2.3219
\]
all lie strictly between $2$ and $3$. This, together with numerical computations extending beyond the range \(m\leq 10\) shown in Table~\ref{tab:numerical values}, suggests the following conjecture.

\begin{conjecture}\label{conj:ineq3}
For every integer $m \geq 3$, we have
\[
    2 f^{(m)}_{n-1} < t^{(m)}_n \quad (n \geq 12) \qquad\text{and}\qquad t^{(m)}_n < 3 f^{(m)}_{n-1} \quad (n \geq 1).
\]
\end{conjecture}
It would be interesting to find a combinatorial proof of the inequalities in Conjecture~\ref{conj:ineq3} by constructing explicit injections.

\section{Geometric relation with Fano generalized Bott manifolds}
\label{sec:fano}

In this section, we first review the terminology and basic properties of Fano generalized Bott manifolds. After that, we associate a locally \(m\)-colored rooted forest with a forest-type Fano generalized Bott manifold of common fiber dimension~\((m-1)\) up to toric isomorphism, which shows that $f_n^{(m)}$ counts the number of toric isomorphism classes of forest-type Fano generalized Bott manifolds of height \(n\) and common fiber dimension~\((m-1)\).

\subsection{Fano generalized Bott manifolds}
A \emph{generalized Bott tower} of height $n$ is a sequence of fiber bundles
\[
\B_n \xrightarrow{\pi_n} \B_{n-1}
\xrightarrow{\pi_{n-1}} \cdots
\xrightarrow{\pi_2} \B_1
\xrightarrow{\pi_1} \B_0=\{\mathrm{pt}\},
\]
where, for each $1\leq i\leq n$, the space $\B_i$ is the projectivization
\[
\B_i
=
\mathbb{P}\bigl(
\underline{\C}\oplus \xi_{i-1}^{1}\oplus \cdots \oplus \xi_{i-1}^{d_i}
\bigr)
\]
of the Whitney sum of the trivial line bundle $\underline{\C}$ and complex line
bundles $\xi_{i-1}^{1},\ldots,\xi_{i-1}^{d_i}$ over $\B_{i-1}$. In particular,
$\B_i$ is a $\C P^{d_i}$-bundle over $\B_{i-1}$. The total space $\B_n$ is called
an $n$-stage \emph{generalized Bott manifold}. If $d_i=1$ for all $i$, then the
tower is called a \emph{Bott tower}, and its total space is called a
\emph{Bott manifold}.

For each $1\leq j\leq n$, let $\gamma_j$ denote the tautological line bundle over
$\B_j$. If $i>j$, we use the same symbol $\gamma_j$ for its pullback to $\B_i$
via the composition
\[
\B_i \xrightarrow{\pi_i} \B_{i-1}
\xrightarrow{\pi_{i-1}} \cdots
\xrightarrow{\pi_{j+1}} \B_j .
\]
With this convention, every line bundle $\xi_{i-1}^{k}$ over $\B_{i-1}$ can be
written in the form
\[
\xi_{i-1}^{k}
=
\bigotimes_{1\leq j<i}
\gamma_j^{\otimes a_{i,j}^{k}},
\qquad
1\leq k\leq d_i,
\]
for some integers $a_{i,j}^{k}\in\Z$. Thus a generalized Bott tower is encoded
by the collection of integers
\begin{equation}\label{eq:integers_a}
\left\{
a_{i,j}^{k}
\;\middle|\;
1\leq j<i\leq n,\ 1\leq k\leq d_i
\right\}.    
\end{equation}
See \cite{CMS-tams} for more details.

For $1\leq j\leq n+1$, set
\[
D_j\coloneqq \sum_{\ell=1}^{j-1} d_\ell,
\qquad
D\coloneqq D_{n+1}=\sum_{\ell=1}^{n}d_\ell .
\]
For $1\leq j\leq n$ and $1\leq k\leq d_j$, let $\vu_j^k$ denote the
$(D_j+k)$-th standard basis vector of $\mathbb Z^D$. We define
\[
\vu_j^0 \coloneqq
\bigl(
\underbrace{0,\ldots,0}_{D_j},
\underbrace{-1,\ldots,-1}_{d_j},
a_{j+1,j}^{1},\ldots,a_{j+1,j}^{d_{j+1}},
\ldots,
a_{n,j}^{1},\ldots,a_{n,j}^{d_n}  
\bigr)^T
\in \mathbb Z^D .
\]
Here, the entries following the block
\(\underbrace{-1,\ldots,-1}_{d_j}\) are omitted when $j=n$.

We write 
\[
\PC(\B_n)
=
\left\{
P_j =\{\vu_j^0,\vu_j^1,\ldots,\vu_j^{d_j}\}
\;\middle|\;
1\leq j\leq n
\right\},
\]
called the \emph{set of primitive collections} of $\B_n$. We call each element in \(P_j\) a \emph{primitive ray generator} of~\(\B_n\).

\begin{lemma}[{\cite[Lemma~3.2]{CLMP3}}]\label{lem:Fano}
The generalized Bott manifold $\B_n$ encoded by the collection of integers
in~\eqref{eq:integers_a} is Fano if and only if there exist nonnegative integer vectors
\[
\vlambda_{i,j}
=
(\lambda_{i,j}^{0},\lambda_{i,j}^{1},\ldots,\lambda_{i,j}^{d_i})
\in \mathbb Z_{\geq 0}^{d_i+1},
\qquad
1\leq j<i\leq n,
\]
such that, for each $1\leq j\leq n$,
\begin{align}
\vu^0_j+\vu_j^1+\cdots+\vu_j^{d_j}
&=
\sum_{i=j+1}^{n}
\left(
\lambda_{i,j}^{0}\vu^0_i
+
\sum_{k=1}^{d_i}\lambda_{i,j}^{k}\vu_i^k
\right),
\label{eq:fano1}\\
\prod_{k=0}^{d_i}\lambda_{i,j}^{k}
&=0
\qquad
\text{for each } i=j+1,\ldots,n,
\label{eq:fano2}\\
\sum_{i=j+1}^{n}\sum_{k=0}^{d_i}\lambda_{i,j}^{k}
&\leq d_j .
\label{eq:fano3}
\end{align}
\end{lemma}

For $j=n$, the sums on the right are empty, so
\eqref{eq:fano1} includes the relation
$$\vu^0_n+\vu_n^1+\cdots+\vu_n^{d_n}=\boldsymbol0.$$
We call the relations~\eqref{eq:fano1}
the \emph{primitive relations} of $\B_n$.

The following lemma is a direct consequence of
\cite[Proposition~2.1.8 and Theorem~2.2.4]{Batyrev} applied to generalized Bott
manifolds. Throughout, we use primed notation, such as ${\vu'}_j^k$, for the
corresponding vectors associated with $\B'_{n'}$.

\begin{lemma}\label{lem:isomorphism-primitive-relations}
Let $\B_n$ and $\B'_{n'}$ be Fano generalized Bott manifolds. Then $\B_n$ and $\B'_{n'}$ are isomorphic as toric varieties if and only if there exists a
bijection
\[
\theta\colon
\bigcup_{j=1}^{n}\{\vu^0_j,\vu_j^1,\ldots,\vu_j^{d_j}\}
\longrightarrow
\bigcup_{j=1}^{n'}\{{\vu'}^0_j,{\vu'}_j^1,\ldots,{\vu'}_j^{d'_j}\}
\]
such that $\theta$ induces a bijection
\[
\PC(\B_n)\longrightarrow \PC(\B'_{n'})
\]
and preserves the corresponding primitive relations.
\end{lemma}

We can explicitly describe the bijection \(\theta\) in the above lemma as follows. 
\begin{corollary}\label{cor:isomorphism}
Let $\B_n$ and $\B'_{n'}$ be Fano generalized Bott manifolds as above.
Let \(\theta\) be a bijection of primitive ray generators inducing a
bijection
\[
\PC(\B_n)\longrightarrow\PC(\B'_{n'}).
\]
Then \(n=n'\), and \(\theta\) is uniquely determined by the following
data:
\begin{enumerate}
    \item a bijection
    \[
    \sigma\colon[n]\longrightarrow[n]
    \]
    satisfying
    \[
    d_j=d'_{\sigma(j)}
    \qquad
    \text{for every }j\in[n];
    \]
    \item for each \(j\in[n]\), a bijection
    \[
    \tau_j\colon
    \{0,1,\ldots,d_j\}
    \longrightarrow
    \{0,1,\ldots,d'_{\sigma(j)}\}.
    \]
\end{enumerate}
More precisely,
\[
\theta(\mathbf u_j^k)
=
{\mathbf u'}_{\sigma(j)}^{\tau_j(k)}
\qquad
\text{for }0\leq k\leq d_j.
\]
Such a bijection is induced by a toric isomorphism if and only if it
preserves all primitive relations.
\end{corollary}
\begin{proof}
The numbers of primitive collections are $n$ and $n'$, so the assumed bijection first gives $n=n'$. 
Since \(\theta\) induces a bijection of primitive collections, for every
\(j\in[n]\) there exists a unique \(\sigma(j)\in[n]\) such that \(\theta(P_j)=P'_{\sigma(j)}.\)
Since \(|P_j|=d_j+1\) and \(|P'_{\sigma(j)}|=d'_{\sigma(j)}+1,\)
we have \(d_j=d'_{\sigma(j)}\). Therefore, the restriction \(\theta|_{P_j}\colon P_j\longrightarrow P'_{\sigma(j)}\) determines a unique bijection \(\tau_j\) satisfying
\[
\theta(\mathbf u_j^k)
=
{\mathbf u'}_{\sigma(j)}^{\tau_j(k)}.
\]
The final assertion follows from
Lemma~\ref{lem:isomorphism-primitive-relations}.
\end{proof}

It is natural to define a directed graph corresponding to a Fano generalized Bott manifold. Each primitive collection \(P_j\) corresponds to a vertex \(j\) with weight \(|P_j|\), and each primitive relation defines a directed edge \(j\to i\) with vector label \(\vlambda_{i,j}\) whenever \(\vlambda_{i,j}\neq \boldsymbol{0}\) for some \(i>j\). Let \(\Gamma_\B\) be the resulting graph arising from \(\B\). Applying Corollary~\ref{cor:isomorphism} to the directed graph \(\Gamma_\B\), we obtain the following.

\begin{corollary}\label{cor:fano-graph}
    Two Fano generalized Bott manifolds \(\B_n\) and \(\B_n'\) are isomorphic as toric varieties if and only if there is an isomorphism \(\sigma\) from \(\Gamma_{\B_n}\) to \(\Gamma_{\B'_n}\) satisfying \[d_j=d'_{\sigma(j)} \qquad(j\in [n]),\]
    and for each \(i\in [n]\), there is a permutation \(\tau_i\) of \(\{0,1,\dots,d_i\}\) such that, for every edge \(j\to i\), 
    \[
        \lambda_{i,j}^k={\lambda^\prime}_{\sigma(i),\sigma(j)}^{\tau_i(k)}\quad\text{ for }k\in \{0,1,\dots,d_i\}.
    \]
\end{corollary}

\subsection{Forest-type Fano generalized Bott manifolds} In this subsection, we restrict our attention to the Fano generalized Bott manifolds satisfying \begin{equation}\label{eq:fano3_strong}
\sum_{i=j+1}^{n}\sum_{k=0}^{d_i}\lambda_{i,j}^{k}
\leq 1 \quad \text{ for all } j=1,\ldots,n-1,
\end{equation}
which is a stronger condition than~\eqref{eq:fano3}.

\begin{lemma}\label{lem:forest-fano}
    Let \(\B_n\) be a Fano generalized Bott manifold satisfying~\eqref{eq:fano3_strong}. Then the underlying graph of \(\Gamma_\B\) is a forest.
\end{lemma}
\begin{proof}
    Since each \(\vlambda_{i,j}\) is a nonnegative integer vector, condition~\eqref{eq:fano3_strong} implies that, for each fixed $j$, there exists at most one nonzero \(\lambda_{i,j}^k\), where \(i>j\) and \(k\in \{0,1,\dots,d_i\}\). Hence,
    if $\vlambda_{i,j}$ is nonzero for some $i>j$, then $\vlambda_{i,j}$ is a standard basis vector of $\mathbb Z^{d_i+1}$, and $\vlambda_{i',j}=\boldsymbol{0}$ for all $i'\neq i$. In other words, we obtain
\begin{equation}\label{eq:coloredFanoBott}
\vu^0_j+\vu_j^1+\cdots+\vu_j^{d_j}
=
\begin{cases}
\vu^k_i
& \text{if $\lambda_{i,j}^k = 1$ for some $i>j$ with some $0\leq k\leq d_i$,}\\
\boldsymbol{0}
& \text{if $\vlambda_{i,j}=\boldsymbol{0}$ for all $i>j$.}
\end{cases}
\end{equation}
Hence, each vertex has at most one outgoing edge. Since every edge of \(\Gamma_\B\) points toward a larger label, the underlying graph is a forest.
\end{proof}

We will call a Fano generalized Bott manifold satisfying~\eqref{eq:fano3_strong} 
\emph{forest-type}. Suppose further that \(\B_n\) has common fiber dimension \((m-1)\), i.e.,
\begin{equation}\label{eq:common-fiber}
    d_1=d_2=\dots=d_n=m-1.
\end{equation}
Then it is not necessary to give a weight to each vertex, and the vector label \(\vlambda_{i,j}\) can be replaced with the color \(k\in \{0,1,\dots,m-1\}\), where the \(k\)th entry of \(\vlambda_{i,j}\) is the unique nonzero entry. Hence for a Fano generalized Bott manifold \(\B_n\) satisfying~\eqref{eq:fano3_strong} and \eqref{eq:common-fiber}, we assign an \(m\)-colored rooted forest \(F\) as follows:
\begin{enumerate}
    \item the vertex set of \(F\) is \([n]\);
    \item if \(\vlambda_{i,j}=\boldsymbol{0}\) for every \(i>j\), then \(j\) is a root of \(F\);
    \item if \(\vlambda_{i,j}\) is a standard basis vector of \(\Z^{m}\) whose \(k\)th entry is nonzero, then we give a color \(k\) to the edge \(j\to i\), where \(j\) is a child of the parent \(i\).
\end{enumerate}
In the following, we prove Theorem~\ref{thm:C} by showing the assignment \[\B_n\longrightarrow F(\B_n)\] induces a bijection between the following sets:
\begin{enumerate}
    \item the toric isomorphism classes of forest-type Fano generalized
    Bott manifolds of common fiber dimension \((m-1)\); and
    \item the locally \(m\)-colored rooted forests,
\end{enumerate}
where we do not assume that a locally \(m\)-colored forest \(F\) is normalized.

\begin{proof}[Proof of Theorem~\ref{thm:C}]
We first show that every locally \(m\)-colored rooted forest arises
from a forest-type Fano generalized Bott manifold of common fiber dimension~\((m-1)\).

Choose an \(m\)-colored rooted forest \(F\) representing a given local color equivalence class on \(n\) vertices. Choose a labeling of its vertices by \([n]\) such that \(j<i\) whenever \(j\) is a child of \(i\). Such a labeling exists because \( F\) is a rooted
forest.
The case $n=0$ corresponds to $\B_0=\{\mathrm{pt}\}$, so assume $n\geq1$.

For \(1\leq j<\ell\leq n\), write \(\mathbf a_{\ell,j}
=
(a_{\ell,j}^{1},\ldots,a_{\ell,j}^{m-1})
\in\Z^{m-1}.\)
We define these vectors recursively, proceeding downward from \(j=n\)
to \(j=1\).

If \(j\) is a root, we set \(\mathbf{a}_{\ell,j}=\boldsymbol{0}\) for every \(\ell>j.\)

Suppose that \(j\to i\) is an edge of color \(k\in\{1,\ldots,m-1\}.\)
Set
\[
\mathbf a_{\ell,j}
=
\begin{cases}
\boldsymbol\epsilon_i^k
& \text{if }\ell=i,\\
\boldsymbol{0}
& \text{if }\ell\neq i,
\end{cases}
\qquad
\ell>j,
\]
where $\boldsymbol\epsilon_i^k\in\Z^{m-1}$ denotes the $k$-th standard basis vector of the $i$-th block.

Finally, suppose that \(j\to i\) is an edge of color \(0\). Set
\[
\mathbf a_{\ell,j}
=
\begin{cases}
\boldsymbol{0}
& \text{if }j<\ell<i,\\
-\mathbf 1
& \text{if }\ell=i,\\
\mathbf a_{\ell,i}
& \text{if }\ell>i,
\end{cases}
\]
where \(\mathbf 1=(1,\ldots,1)\in\Z^{m-1}.\)
This recursion is well-defined because \(i>j\), so the vectors
\(\mathbf a_{\ell,i}\) have already been defined.

Use the entries \(a_{\ell,j}^{r}\) as the integers in
\eqref{eq:integers_a}. The resulting generalized Bott manifold satisfies
\[
\vu^0_j+\vu_j^1+\cdots+\vu_j^{m-1}
=
\begin{cases}
\boldsymbol{0}
& \text{if \(j\) is a root,}\\
\vu_i^k
& \text{if \(j\to i\) has color \(k\).}
\end{cases}
\]
Thus, for each \(j\), all coefficients
\(\lambda_{i,j}^{k}\) vanish except possibly one coefficient, which is
equal to~\(1\). Consequently,
\[
\sum_{i=j+1}^{n}\sum_{k=0}^{m-1}\lambda_{i,j}^{k}
\leq1
\leq d_j.
\]
Condition~\eqref{eq:fano2} is also satisfied. Hence, by
Lemma~\ref{lem:Fano}, the resulting generalized Bott manifold is Fano
and satisfies~\eqref{eq:fano3_strong} and \eqref{eq:common-fiber}. Its associated locally
\(m\)-colored rooted forest is precisely \( F\).

It remains to compare the equivalence relations. Let \(\B_n\) and \(\B'_{n}\) be forest-type Fano generalized Bott manifolds, and suppose
that
\[
\theta\colon
\bigcup_jP_j\longrightarrow\bigcup_jP'_j
\]
is a bijection preserving primitive collections and primitive relations.
By Corollary~\ref{cor:fano-graph}, there exist a permutation \(\sigma\) on \([n]\)
and a local color permutation \(\tau_i\) such that \(\lambda_{i,j}^k={\lambda'}_{\sigma(i),\sigma(j)}^{\tau_i(k)}\).

If the primitive relation associated with \(P_j\) has right-hand side
\(\boldsymbol{0}\), then the primitive relation associated with
\(P'_{\sigma(j)}\) also has right-hand side \(\boldsymbol{0}\).
Therefore, roots are preserved.

If the primitive relation associated with \(P_j\) has right-hand side
\(\mathbf u_i^k\), applying \(\theta\) gives
\[
\sum_{r=0}^{d'_{\sigma(j)}}
{\mathbf u'}_{\sigma(j)}^r
=
{\mathbf u'}_{\sigma(i)}^{\tau_i(k)}.
\]
Thus, the edge \(j\to i\) of color \(k\) is sent to the edge \(\sigma(j)\longrightarrow\sigma(i)\)
of color \(\tau_i(k)\). Hence, \(\sigma\) together with the maps
\(\tau_i\) defines a local color equivalence
\( F(\B_n)
\longrightarrow
 F(\B'_{n}).\)

Conversely, suppose that the two locally \(m\)-colored rooted forests
are locally color-equivalent via \(\sigma\) and \(\{\tau_i\}\). Define
\[
\theta(\mathbf u_i^k)
=
{\mathbf u'}_{\sigma(i)}^{\tau_i(k)}.
\]
Then \(\theta\) induces a bijection of primitive collections. The local
color-equivalence condition implies that \(\theta\) preserves every
primitive relation. Lemma~\ref{lem:isomorphism-primitive-relations}
therefore implies that \(\B_n\) and \(\B'_{n}\) are isomorphic as toric
varieties.
\end{proof}

We say that a generalized Bott manifold \(\B\) is \emph{indecomposable} if it is not isomorphic to a product of lower dimensional generalized Bott manifolds (as toric varieties). Otherwise, we say that \(\B\) is \emph{decomposable}. Then each connected component of a locally \(m\)-colored rooted forest corresponds to an indecomposable Fano generalized Bott manifold satisfying \eqref{eq:fano3_strong} and \eqref{eq:common-fiber}.

\begin{corollary}
    There are \(f_n^{(m)}\) toric isomorphism classes of forest-type
    Fano generalized Bott manifolds of height \(n\) and common fiber
    dimension \(m-1\). Exactly \(t_n^{(m)}\) of these classes are
    represented by indecomposable manifolds.
\end{corollary}

\section*{Acknowledgements}
The authors thank Suyoung Choi for sharing an argument that inspired the construction of \(\psi\) in the proof of Theorem~\ref{thm:psi}.
Eunmi Kim was supported by Basic Science Research Program through the National Research Foundation of Korea(NRF) funded by the Ministry of Education(RS-2026-25554037).
Seonjeong Park was supported by the National Research Foundation of Korea(NRF) grant funded by the Korea government(MSIT) (RS-2026-25490927).

\end{document}